\documentclass[11pt]{amsart}
\usepackage{amsmath,amssymb,mathtools,mathrsfs}
\usepackage[colorlinks=true,allcolors=blue]{hyperref}
\newtheorem{theorem}{Theorem}[section]
\newtheorem{proposition}[theorem]{Proposition}
\newtheorem{lemma}[theorem]{Lemma}
\newtheorem{corollary}[theorem]{Corollary}
\theoremstyle{definition}

\newtheorem{example}[theorem]{Example}
\theoremstyle{remark}
\newtheorem{remark}[theorem]{Remark}
\newcommand{\Q}{\mathbb Q}

\newcommand{\Lie}{\mathbb L}
\newcommand{\Hom}{\operatorname{Hom}}
\newcommand{\GL}{\operatorname{GL}}
\newcommand{\Tor}{\operatorname{Tor}}
\newcommand{\im}{\operatorname{Im}}
\newcommand{\Norm}{\operatorname{N}}
\newcommand{\Gr}{\operatorname{Gr}}
\newcommand{\M}{\mathcal M}
\newcommand{\I}{\mathcal I}
\newcommand{\Ocal}{\mathcal O}

\newcommand{\Syz}{\operatorname{Syz}}
\newcommand{\pd}{\operatorname{pd}}
\newcommand{\hh}{\mathfrak h}
\newcommand{\gLie}{\mathfrak g}

\emergencystretch=2em\date{}
\title[Coformality and rational homotopy types]{Coformality and the classification of rational homotopy types via loop space homology}\hypersetup{pdftitle={Coformality and the classification of rational homotopy types via loop space homology}}

\keywords{Coformality, homotopy Lie algebra, syzygy, Perron number, loop space}
\begin{document}

\author{Yang Bai}
\address{School of Mathematical Sciences, Nankai University, Tianjin 300071, P.R.China}
\email{1687694204@qq.com}

\author{Jian Liu}
\address{Mathematical Science Research Center, Chongqing University of Technology, Chongqing 400054, P.R.China}
\email{liujian@cqut.edu.cn}

\author{Xiugui Liu}
\address{School of Mathematical Sciences and LPMC, Nankai University, Tianjin 300071, P.R.China}
\email{xgliu@nankai.edu.cn}

\author{Chaoshun Yang}
\address{School of Mathematical Sciences, Nankai University, Tianjin 300071, P.R.China}
\email{1296736185@qq.com}

\thanks{The third author was supported in part by the National Natural Science Foundation of China (Grant No. 12171165).}
\subjclass[2020]{Primary 55P62; Secondary 55P35, 16S37}

\begin{abstract}
Let $N\ge2$ and suppose that rational loop homology is supported in multiples of $N$. We prove that coformality holds below rational homological dimension $(N+1)^2$ and that this bound is sharp. At and below the threshold we classify finite simply connected spaces up to rational homotopy by admissible graded Lie algebras. The $(N+2)$nd syzygy of the trivial module determines the obstruction to coformality. We then study how much freedom remains when the loop series is fixed. For quadratic and cubic Perron numbers we describe the relation spaces of optimal models, determine the cardinalities of their moduli and analyze formality and the fibers of the ordinary Poincar\'e polynomial.
\end{abstract}
\maketitle
\setcounter{tocdepth}{1}
{\small\tableofcontents}
\clearpage
\section{Introduction and main results}
How much of the rational homotopy type of a space can be recovered from the degrees in which its loop homology is supported? We first determine when this support forces coformality. We then identify the extra Lie generators that can occur at the first exceptional dimension. Finally we ask how many rational types remain possible when the dimensions of all the loop homology groups are prescribed as well.
\subsection{The sharp coformality bound}

For a simply connected space $X$ of finite type, write $\gLie_X=\pi_*(\Omega X)\otimes\Q$, with the Samelson bracket, and $h(X)=\sup\{i:H_i(X;\Q)\ne0\}$. A space is coformal if its rational differential graded Lie model is quasi-isomorphic to $(\gLie_X,0)$. The Lie model of a coformal space is thus determined, up to quasi-isomorphism, by its homotopy Lie algebra. In general, however, the homotopy Lie algebra need not determine the rational homotopy type. The classical theory of formal and coformal spaces was developed by Neisendorfer and Miller \cite{NM}; the relation with Koszul duality is studied in \cite{Berglund}. More general moduli of spaces with prescribed homotopy Lie algebra are considered by F\'elix, Fuentes and Murillo \cite{FFM}.

We impose the following sparseness condition, for a fixed integer $N\geq2$:
\begin{equation}\label{sparse}
 H_i(\Omega X;\Q)=0\quad\text{if }N\nmid i.
\end{equation}
The Milnor--Moore theorem \cite{MM} identifies this condition with the corresponding support condition on $\gLie_X$. Put
\[
 D=(N+1)^2,\qquad M=D-1=N(N+2).
\]

\begin{theorem}\label{main-sharp}
Let $N\geq2$ and let $X$ be a simply connected CW-complex of finite rational type. Suppose that $H_i(\Omega X;\Q)=0$ whenever $N\nmid i$. If
\[
 h(X)\leq (N+1)^2-1,
\]
then $X$ is coformal. The bound is sharp even among finite simply connected CW-complexes: the fat wedge of $N+2$ copies of $S^{N+1}$ has dimension $(N+1)^2$, satisfies the stated sparsity condition, and is not coformal.
\end{theorem}

For clarity, the dimension in the hypothesis is the largest degree of nonzero rational homology; it is bounded above by the CW dimension. Thus the theorem also determines the largest uniform CW dimension bound for coformality under the given sparsity assumption. The use of rational homological dimension makes the sufficient condition invariant under rational homotopy equivalence. The fat wedge is a classical space; its role here is to establish the optimality of this uniform bound. The loop space splitting used for it is due to Porter \cite{Porter}; the noncoformality of fat wedges is also discussed in Papadima--Suciu \cite{PS}. Their rescaling results and the Koszul-space characterization of Berglund \cite{Berglund} concern related but different hypotheses. Higher Whitehead bracket criteria for formality of differential graded Lie algebras are developed in \cite{BM}. In contrast, the argument below imposes only support and homological dimension restrictions on the given space.

\subsection{Classification at the first exceptional dimension}
The fat wedge shows that the dimension hypothesis cannot be relaxed. Yet the new generators in the full homotopy Lie algebra are constrained by the low-degree brackets. To make this precise we now restrict to finite complexes.

Let $\mathscr X_N$ denote the set of rational homotopy types of finite simply connected CW-complexes satisfying \eqref{sparse} and $h(X)\leq D$. For such a space put
\[
 \hh_X=\langle (\gLie_X)_{\leq M}\rangle_{\rm Lie}.
\]
Here the right side denotes a subalgebra, not a quotient. For a positive graded Lie algebra $\hh$ of finite type supported in degrees divisible by $N$, set $A=U(\hh)$. We call $\hh$ admissible if
\begin{equation}\label{admissible}
 \Tor^A_{j,q}(\Q,\Q)=0\quad (1\leq j\leq N+1,\ j+q>D).
\end{equation}
The second index denotes internal degree. Let $\mathscr A_N$ be the set of isomorphism classes of such Lie algebras.
\begin{theorem}\label{main}
The assignment $X\mapsto\hh_X$ induces a bijection $\mathscr X_N\to\mathscr A_N$. Every admissible Lie algebra has a realization by a finite $N$-connected CW complex of dimension at most $D$. Moreover, for $X,Y\in\mathscr X_N$,
\[
 X\simeq_\Q Y\quad\Longleftrightarrow\quad
 (\gLie_X)_{\leq M}^{\rm tr}\cong(\gLie_Y)_{\leq M}^{\rm tr},
\]
where the superscript denotes the graded quotient by degrees greater than $M$.
\end{theorem}

The theorem does not claim that testing admissibility of an arbitrary finitely presented Lie algebra is a terminating algorithm. It gives an algebraic necessary and sufficient condition and an explicit construction from a minimal Lie resolution.

The classification raises a second question. Given the subalgebra $\hh_X$, which additional classes are needed to recover $\gLie_X$? The answer involves a single step of a minimal free resolution.

For a connected graded algebra $A$, write $\Syz_A^k(\Q)$ for the $k$th syzygy of the trivial left module in a minimal graded free resolution, with $\Syz_A^1(\Q)=A^+$. We use the internal grading on syzygies. Let $s^NC$ denote the vector space $C$ with degrees increased by $N$; its graded module action is the suspension action $a(s^Nc)=(-1)^{N|a|}s^N(ac)$.
\begin{theorem}\label{obmain}
Let $X\in\mathscr X_N$, $A=U(\hh_X)$, and $C=\Syz_A^{N+2}(\Q)$. Then
\begin{equation}\label{semimain}
 \gLie_X\cong \hh_X\ltimes\Lie(s^NC),
\end{equation}
where the action extends the suspended $\hh_X$-module action on $C$ by derivations. In particular $X$ is coformal if and only if $C=0$, or equivalently $\pd_A\Q\leq N+1$. A pair $(\hh,C)$ is realized as the low-degree Lie algebra and the obstruction module of a space in $\mathscr X_N$ if and only if $\hh$ is admissible and $C\cong\Syz_{U(\hh)}^{N+2}(\Q)$. Its realization is unique up to rational homotopy equivalence.
\end{theorem}

In addition, Theorem~\ref{essential} identifies the relative indecomposables $\gLie_X/(\hh_X+[\gLie_X,\gLie_X])$ with $s^N\Tor^{U(\hh_X)}_{N+2}(\Q,\Q)$, and Proposition~\ref{attach} describes the corresponding attaching classes. The principal tool is a last-letter filtration of the universal enveloping algebra of a free differential graded Lie algebra. It enables us to compute the homology of a truncation of a bigraded resolution without imposing an inertness hypothesis.

\subsection{Optimal types for quadratic and cubic series}
The classification above uses the Lie bracket. How much of the classification survives if we retain only the dimensions of the graded pieces of loop homology? We address this question for two families in which the optimal models admit explicit presentations.

Let $X$ be a finite simply connected CW-complex. Its loop space Poincar\'e series is defined by
\[
 P_{\Omega X}(t)=\sum_{i\geq0}\dim H_i(\Omega X;\Q)t^i.
\]
The radius of convergence of this series and its relationship with the rational homotopy type of $X$ have been studied by F\'elix and Thomas \cite{FT}. Liu, Xie and Liu \cite{LXL} considered the realization of radii by means of quadratic and cubic algebraic equations. Here we consider a different question. We fix the entire series, restrict the dimension of the realizing space to the minimum possible value, and study the rational homotopy types of all such spaces.

A Perron number is a real algebraic integer $\alpha>1$ whose other algebraic conjugates have modulus strictly less than $\alpha$. Let $\alpha_1=\alpha,\alpha_2,\ldots,\alpha_d$ be its conjugates and put
\begin{equation}\label{FN}
 F_N(t)=\prod_{i=1}^d(1-\alpha_i^Nt^N)=Q_N(t^N).
\end{equation}
The polynomial $Q_N$ has integral coefficients and degree $d$. Write $\Norm(\alpha)$ for the algebraic norm. The coefficient of $u^d$ in $Q_N(u)$ is $(-1)^d\Norm(\alpha)^N$. For a polynomial $F$ with constant term one define
\[
 \delta(F)=\min\{\dim X:X\text{ is finite and simply connected},\ P_{\Omega X}=F^{-1}\}.
\]
The value is $+\infty$ if there is no realization. When it is finite, let $\M(F)$ be the set of rational homotopy types represented by spaces achieving this minimum. We write $\M_N(\alpha)=\M(F_N)$.

For $d=2,3$ the highest nonzero coefficient of $Q_N$ gives a lower bound on the dimension of a realization (Corollary~\ref{dimension}). The constructions in Section~\ref{sec:perron} attain this bound for large $N$. Its significance here is that all minimizing spaces then fall under Theorem~\ref{main-sharp}. Thus the remaining ambiguity lies in the Lie relations.

\begin{theorem}\label{main-card}
Let $\alpha$ be a Perron number of degree $d=2$ or $3$. For all sufficiently large $N$,
\[
\delta(F_N)=\begin{cases}
dN+1,& (-1)^d\Norm(\alpha)^N<0,\\[2pt]
dN+2,& (-1)^d\Norm(\alpha)^N>0,
\end{cases}
\]
and every minimum-dimensional realization is coformal. Furthermore,
\begin{equation}\label{cardinality}
 |\M_N(\alpha)|=
 \begin{cases}
  1,&d=2,\ \Norm(\alpha)^N<0,\\
  \aleph_0,&d=2,\ \Norm(\alpha)^N>0,\\
  \aleph_0,&d=3.
 \end{cases}
\end{equation}
In the infinite cases there are infinitely many distinct types with the same ordinary Poincar\'e polynomial.
\end{theorem}

For a quadratic polynomial we can determine exactly the possible Betti numbers, rather than just exhibit a family of distinct realizations.
\begin{theorem}\label{main-betti}
Let $N\geq2$, $a\geq1$ and $b\neq0$ be integers, and put $F(t)=1-at^N+bt^{2N}$. If $b<0$, the unique optimal rational type is
\[
 \bigvee^a S^{N+1}\vee\bigvee^{-b}S^{2N+1}.
\]
If $1\leq b\leq\lfloor a^2/4\rfloor$, then $\delta(F)=2N+2$, every optimal realization is formal and coformal, and the possible ordinary Poincar\'e polynomials are exactly
\begin{equation}\label{bettiquad}
 1+at^{N+1}+(r-b)t^{2N+1}+rt^{2N+2},\qquad
 b\leq r\leq\lfloor a^2/4\rfloor.
\end{equation}
In particular, for a quadratic Perron number with $b_N=\Norm(\alpha)^N>0$, the number of different ordinary Poincar\'e polynomials, for sufficiently large $N$, is
\[
 \left\lfloor\frac{(\alpha^N+\alpha_2^N)^2}{4}\right\rfloor-b_N+1
 \sim\frac{\alpha^{2N}}4.
\]
\end{theorem}

In degree three the structure of the differential of a minimal Lie model becomes more complicated. It may contain terms of bracket length three. This leads to the distinction between formality and coformality.
\begin{theorem}\label{main-formal}
Let $\alpha$ be a cubic Perron number and let $N$ be sufficiently large. If $\Norm(\alpha)^N>0$, all optimal realizations are formal and coformal. If $\Norm(\alpha)^N<0$, there exists a finite-dimensional graded commutative algebra $H_N$ for which the set
\[
 \{[X]\in\M_N(\alpha): H^*(X;\Q)\cong H_N\}
\]
is countably infinite. Exactly one of these rational types is formal, and all are coformal.
\end{theorem}

Let $\mathcal B_N$ denote the number of distinct ordinary Poincar\'e polynomials of optimal realizations, and let $\mathcal B_N^\infty$ count those polynomials whose fiber in $\M_N(\alpha)$ is infinite.
\begin{theorem}\label{main-growth}
For a quadratic or cubic Perron number $\alpha$, the following estimates hold along the indicated sign branches as $N\to\infty$:
\[
\begin{array}{c|c|c}
 d & \text{sign of leading coefficient of } Q_N & \mathcal B_N\\ \hline
 2 & - & 1\\
 2 & + & \sim \alpha^{2N}/4\\
 3 & - & \sim \alpha^{2N}/4\\
 3 & + & \Theta(\alpha^{5N}).
\end{array}
\]
In particular, the logarithmic growth exponent in the positive cubic branch is $5\log\alpha$.
\end{theorem}
\begin{theorem}\label{main-density}
In the positive quadratic and negative cubic branches,
\[
 0\leq 1-\frac{\mathcal B_N^\infty}{\mathcal B_N}
 =O(\alpha^{-N}).
\]
Thus asymptotically almost every ordinary Poincar\'e polynomial in either branch supports countably infinitely many optimal rational types.
\end{theorem}

We prove a stronger, necessary and sufficient condition for formality in Section~\ref{sec:formality}. The condition is expressed by a quotient of finite-dimensional vector spaces, and it is obtained directly from the allowed changes of generators in the minimal Quillen model. It also gives a description of the rational types with a fixed cohomology algebra.

The theory of inert attachments and strongly free relations is classical; see Anick \cite{Anick} and F\'elix--Thomas \cite{FTH}. Likewise, deformation theory provides a general description of rational homotopy types with fixed cohomology algebra; see Halperin--Stasheff \cite{HS} and Schlessinger--Stasheff \cite{SS}. The present problem imposes the additional conditions of a prescribed loop space series and minimum dimension. Our main tools are a sparse resolution argument valid beyond the two-stage case, the more explicit two-stage differential Lie model in low degrees, and arithmetic growth of the coefficients in \eqref{FN}. We do not claim a classification of all strongly free subspaces up to linear equivalence. Rather, we identify the exact orbit problem, determine its cardinality in the stated asymptotic range, compute a formality obstruction within it, and obtain quantitative results on the number and the sizes of the fibers of the ordinary Poincar\'e polynomial.

\subsection{Organization of the proofs}
Sections~\ref{sec:inert} and~\ref{sec:sharp} establish the dimension bound and its sharpness. Sections~\ref{critical}--\ref{class} construct the critical model and prove the classification. Sections~\ref{intrinsic} and~\ref{examples} interpret the obstruction geometrically. We then analyze the relation spaces and their orbits in Sections~\ref{sec:structure}--\ref{sec:perron}.

\section{Degree restrictions, sparse resolutions and inert attachments}\label{sec:inert}
All vector spaces, Lie algebras and homology groups will be taken over $\Q$. We use homological grading for differential graded Lie algebras, so that $|\partial|=-1$. Write $\Lie(V)$ for the free graded Lie algebra on a positively graded vector space $V$, and $T(V)$ for its universal enveloping algebra. A minimal Quillen model of a simply connected rational space of finite type is a free differential Lie algebra $(\Lie(V),\partial)$ with decomposable differential, where $sV\cong\widetilde H_*(X;\Q)$ as graded vector spaces. We use the existence, uniqueness and cellular realization of such models as in \cite{FHT,NM,Quillen}.

\begin{lemma}\label{bar}
Let $A=H_*(\Omega X;\Q)$, and suppose that $A_q=0$ if $N\nmid q$. In the homological bar spectral sequence
\[
 E^2_{p,q}=\Tor^A_{p,q}(\Q,\Q)\Longrightarrow H_{p+q}(X;\Q),
 \qquad d_j:E^j_{p,q}\longrightarrow E^j_{p-j,q+j-1},
\]
every entry with $q\leq N(N+1)$ survives to $E^\infty$. If $N\geq2$ and $\dim X\leq3N+2$, the possible positive homology degrees of $X$ are
\begin{equation}\label{homdeg}
 N+1,\quad 2N+1,\quad 2N+2,\quad 3N+1,\quad 3N+2.
\end{equation}
\end{lemma}
\begin{proof}
The reduced bar complex of $A$ in length $p>0$ is supported in internal degrees $q\geq pN$ with $N\mid q$. The only entry of length zero is the unit at $(0,0)$. These restrictions hold on every page. A nonzero differential requires $N\mid(j-1)$, hence $j\geq N+1$. If $q\leq N(N+1)$, then $p\leq N+1$ and an outgoing differential must vanish since its target has length at most zero and positive internal degree. An incoming differential would have source $(p+j,q-j+1)$ and require
\[
 q\geq(p+j)N+j-1\geq pN+N(N+2),
\]
a contradiction. This proves the survival assertion. The convergence follows from the usual bar filtration, which is finite in each total degree. For $p+q\leq3N+2$ and $p>0$, one has $q\leq3N$ since $N\geq2$. If $q=N,2N,3N$, the possible lengths are respectively $1$, $1,2$ and $1,2$ in this total-degree range. This gives \eqref{homdeg}.
\end{proof}

\begin{corollary}\label{dimension}
Suppose $P_{\Omega X}^{-1}=1+\sum_{i=1}^d q_it^{iN}$ with $q_d\ne0$ and $d\leq N+1$. Then
\[
\dim X\geq \begin{cases}
dN+1,& q_d<0,\\[2pt]
dN+2,& q_d>0.
\end{cases}
\]
\end{corollary}
\begin{proof}
In each internal degree the Euler characteristic of the reduced bar complex gives
\begin{equation}\label{euler}
 P_A(t)^{-1}=\sum_{p,q}(-1)^p\dim\Tor^A_{p,q}(\Q,\Q)t^q.
\end{equation}
Indeed, its alternating sum before taking bar homology is the geometric series in $-(P_A-1)$. All sums are finite in a fixed internal degree. If $q_d<0$, an odd positive length contributes in internal degree $dN$; if $q_d>0$, an even positive length contributes. Lemma~\ref{bar} implies that the relevant term survives. The resulting homology degree is at least $dN+1$ or $dN+2$, respectively.
\end{proof}

We now prove a bigraded vanishing result that does not require a two-stage model. Throughout, the ordinary homological degree of an element of bidegree $(p,q)$ is $p+q$, and the differential has bidegree $(-1,0)$.

\begin{lemma}\label{sparse-resolution}
Let $N\geq2$, and let $D=(T(V),\partial)$ be an augmented free differential graded associative algebra with a bigrading induced by
\[
 V=\bigoplus_{0\leq p\leq N-1,\ q\in N\mathbb Z_{>0}}V_{p,q}.
\]
Suppose that $\partial$ lowers the first degree by one and preserves the second, and that $H_i(D)=0$ whenever $N\nmid i$. Then $H_{p,q}(D)=0$ for all $p>0$. In particular, if $D$ is the enveloping algebra of a differential Lie algebra with the same bigrading on its free generators, the natural projection onto its degree-zero auxiliary homology is a quasi-isomorphism of differential Lie algebras.
\end{lemma}
\begin{proof}
Since the ordinary degree is $p+q$ and $N\mid q$, homology in auxiliary degrees $1,\ldots,N-1$ is zero. Suppose there is nonzero homology in positive auxiliary degree and let $m$ be the least such degree. Then $m\geq N$.

Separating tensor words according to their last letter gives an identification $D_+=D\otimes V$ of bigraded vector spaces, where $D_+$ is the augmentation ideal. This identification need not be a chain isomorphism. For $0\leq j\leq N-1$ let
\[
 F_j=D\otimes\bigoplus_{p\leq j}V_{p,*}\subseteq D_+.
\]
These are subcomplexes: differentiating the last letter of auxiliary degree $j$ produces words whose auxiliary degree is $j-1$, so their last letters have auxiliary degree at most $j-1$. There is no scalar term, since the differential preserves the strictly positive internal degree. Moreover, $\partial V_{0,*}=0$. Thus $F_0=D\otimes V_{0,*}$ as complexes, and for $1\leq j\leq N-1$ the quotient $F_j/F_{j-1}$ is $D\otimes V_{j,*}$ with differential on the first factor. Consequently
\[
 H_{m,*}(F_j/F_{j-1})
 = H_{m-j,*}(D)\otimes V_{j,*}=0,
\]
where the internal grading on the tensor product is understood to be the sum. Indeed, $0<m-j<m$. The homology exact sequences of the filtration yield a surjection
\[
 H_{m,*}(D)\otimes V_{0,*}\longrightarrow H_{m,*}(D_+)=H_{m,*}(D).
\]
It is induced by multiplication. Since the internal degree of each generator is strictly positive, this surjection is impossible in the least internal degree in which $H_{m,*}(D)$ is nonzero. This contradiction proves the assertion.

For the Lie version let $L=(\Lie(V),\partial)$. The graded PBW symmetrization identifies $L$ with the symmetric-length-one direct summand of its enveloping complex, respecting both auxiliary and internal degrees. Thus $H_{p,*}(L)=0$ for $p>0$. Since $\partial L_{0,*}=0$, the subspace $\partial L_{1,*}$ is an ideal in $L_{0,*}$. The map
\[
 L\longrightarrow (L_{0,*}/\partial L_{1,*},0)
\]
which is the quotient map in auxiliary degree zero and zero in positive auxiliary degree, preserves the bracket and commutes with the differential. By the vanishing just proved it induces an isomorphism in homology. This gives the asserted quasi-isomorphism.
\end{proof}

\begin{proposition}\label{rigidity-lower}
Suppose that $N\geq2$, $X$ is simply connected of finite rational type, and $H_*(\Omega X;\Q)$ is supported in degrees divisible by $N$. If $h(X)\leq N(N+2)$, then its minimal Quillen model admits a bigrading as in Lemma~\ref{sparse-resolution}. In particular, $X$ is coformal.
\end{proposition}
\begin{proof}
Let $(\Lie(V),\partial)$ be its minimal Lie model, with $V\cong s^{-1}\widetilde H_*(X;\Q)$. We use the support conditions in the bar spectral sequence of Lemma~\ref{bar}, not a global collapse assertion. A nonzero positive-total-degree term $E^\infty_{s,q}$ has $s\geq1$, $q\geq sN$ and $N\mid q$. The dimension hypothesis gives
\[
 s(N+1)\leq s+q\leq N(N+2)=(N+1)^2-1.
\]
Hence $s\leq N$. For each fixed positive total degree $k=s+q$ there is at most one such $s$, since $1\leq s\leq N$ and $s\equiv k\pmod N$. Thus the degrees of the generators of $V$ have unique expressions $p+q$, where
\begin{equation}\label{sharp-bigrade}
 0\leq p\leq N-1,\qquad N\mid q,\qquad q\geq(p+1)N.
\end{equation}
Assign to each generator the bidegree $(p,q)$ in this expression. No choice of a compatible splitting of a spectral sequence differential is needed. Extend the two degrees additively to the free Lie algebra.

We claim that $\partial$ has bidegree $(-1,0)$. In fact, take $v\in V_{p,q}$ and a nonzero bracket word $w$ occurring in $\partial v$. Let $(P,Q)$ be the bidegree of $w$, and let $\ell$ be its bracket length. Minimality implies $\ell\geq2$. By \eqref{sharp-bigrade},
\[
 Q\geq (P+\ell)N,\qquad |w|=P+Q\geq (N+1)P+\ell N.
\]
On the other hand $P+Q=p+q-1$, so $P\equiv p-1\pmod N$. If $P\ne p-1$, nonnegativity of $P$ and $0\leq p\leq N-1$ imply $P\geq N-1$. It follows that
\[
 |w|\geq (N+1)(N-1)+2N=N(N+2)-1.
\]
But $|w|=|v|-1\leq h(X)-2\leq N(N+2)-2$, a contradiction. Therefore $P=p-1$ and $Q=q$. When $p=0$, no such word is possible and the differential is zero on these generators. This proves the claim.

The enveloping algebra $D=(T(V),\partial)$ computes $H_*(\Omega X;\Q)$. Lemma~\ref{sparse-resolution} gives a differential Lie quasi-isomorphism from $(\Lie(V),\partial)$ to its homology with zero differential. Thus $X$ is coformal, as required.
\end{proof}

\begin{remark}
The bound in Proposition~\ref{rigidity-lower} is a bound on $h(X)$, not on the maximal generator degree in a Sullivan model. In particular it does not require finite-dimensional rational homotopy groups. The argument is also independent of the parity of $N$.
\end{remark}

Let $V$ and $Z$ be positively graded finite-dimensional vector spaces. Consider a free differential Lie algebra
\begin{equation}\label{two-stage}
 (\Lie(V\oplus Z),\partial),\qquad
 \partial V=0,\quad \partial Z\subseteq\Lie(V).
\end{equation}
We call its relation family inert if the canonical projection of differential associative algebras
\begin{equation}\label{projection}
 (T(V\oplus Z),\partial)\longrightarrow T(V)/(\partial Z)
\end{equation}
is a quasi-isomorphism. Here the quotient on the right has zero differential and the parentheses denote a two-sided ideal. This is the strongly free condition expressed in terms of the noncommutative Shafarevich complex. The use of this definition also specifies the meaning of inertia for relations of different degrees.

\begin{lemma}\label{inert-sparse}
Assume that $N\geq2$, all degrees of generators of $V$ are positive multiples of $N$, and all degrees of generators of $Z$ are of the form $jN+1$, $j\geq1$. If the homology of $D=(T(V\oplus Z),\partial)$ is supported in degrees divisible by $N$, then the relation family in \eqref{two-stage} is inert.
\end{lemma}
\begin{proof}
Give the generators in $V$ auxiliary degree zero and those in $Z$ auxiliary degree one, and subtract the auxiliary degree from the ordinary degree to obtain the internal degree. The differential has bidegree $(-1,0)$, and the generators satisfy the hypotheses of Lemma~\ref{sparse-resolution}. Hence the positive auxiliary homology vanishes. In auxiliary degree zero the homology is precisely $T(V)/(\partial Z)$. This proves that \eqref{projection} is a quasi-isomorphism.
\end{proof}

\begin{lemma}\label{inert-hilbert}
If the family in \eqref{two-stage} is inert, the corresponding rational space is coformal and
\begin{equation}\label{inert-series}
 P_{\Omega X}(t)^{-1}=1-\sum_i(\dim V_i)t^i+\sum_i(\dim Z_i)t^{i-1}.
\end{equation}
Conversely, the following sufficient condition guarantees inertia. Suppose the nonzero relations have distinct leading tensor monomials, with respect to a multiplicative monomial order respecting internal degree, such that none contains another as a proper subword and no nonempty proper suffix of a leading monomial is a prefix of any leading monomial. Then the relation family is inert.
\end{lemma}
\begin{proof}
The canonical Lie projection is
\[
 (\Lie(V\oplus Z),\partial)\longrightarrow(\Lie(V)/(\partial Z),0).
\]
Its universal enveloping map is \eqref{projection}. The graded PBW symmetrization is natural and compatible with differentials, and identifies the Lie algebra with the symmetric-length-one direct summand of its enveloping complex. Hence the Lie projection is also a quasi-isomorphism. It follows that the space is coformal. The alternating sum in auxiliary degree of the tensor algebra, keeping the internal degree, is the formal geometric series
\[
 \big(1-P_V(t)+t^{-1}P_Z(t)\big)^{-1},
\]
where $P_V,P_Z$ denote the graded dimension series. Since the positive auxiliary homology vanishes, the alternating sum equals the series of $H_{0,*}$. By the loop space interpretation of the universal enveloping algebra, this proves \eqref{inert-series}.

The final assertion is the combinatorially free leading-word criterion of Anick \cite[Theorem 3.2]{Anick}. For clarity, it can also be seen on the complex in \eqref{projection}. Normalize the leading coefficients to one and filter tensor words by the expanded word obtained by replacing every $Z$-letter by the leading monomial of its relation. The differential preserves or lowers this word. In each internal degree the filtration is finite. On the associated graded complex the differential replaces a $Z$-letter by its leading monomial. In a fixed expanded word, occurrences of relation monomials are pairwise disjoint by the hypotheses. The basis of this part of the complex consists of all choices of a subset of these occurrences to mark by $Z$-letters. The differential removes one mark with a nonzero sign. If there is an occurrence, this is the tensor product of two-term acyclic complexes (equivalently, it is the augmented simplex complex, with the Koszul signs). If there is none, the complex is concentrated in auxiliary degree zero. The associated graded homology vanishes in positive auxiliary degrees and hence so does the homology of $D$.
\end{proof}

We will use the criterion in two forms. If $E,G$ have disjoint bases of closed generators, all in degree $N$, any linear subspace of $[E,G]$ has a basis of inert relations. Indeed, order the $E$-letters before the $G$-letters in decreasing order, and row-reduce the matrix of coefficients of the $eg$ monomials. The resulting leading words are distinct $eg$ and have no overlaps. The same argument applies to mixed relations between a set of generators of degree $N$ and a disjoint set of generators of degree $2N$, with all leading words running from a fixed first set to a fixed second set. One may use weighted degree followed by word length and lexicographic order. The preceding observation also applies when $N$ is odd: the graded commutator $[e,g]=eg-(-1)^Nge$ still has leading word $eg$.

\section{Sharpness of the coformality bound}\label{sec:sharp}
We first recall the dimension obstruction for a coformal space. This also gives a direct method of detecting noncoformality in the example below.

\begin{lemma}\label{coformal-obstruction}
Let $X$ be simply connected of finite rational type, with $h(X)<\infty$. If $X$ is coformal and not rationally contractible, then $P_{\Omega X}^{-1}$ is an integral polynomial and
\[
 \deg P_{\Omega X}^{-1}\leq h(X)-1.
\]
More precisely, a nonzero coefficient of $t^j$, $j>0$, implies $h(X)\geq j+1$ if it is negative and $h(X)\geq j+2$ if it is positive.
\end{lemma}
\begin{proof}
Let $L_X=\pi_*(\Omega X)\otimes\Q$. Coformality identifies the rational chains of $X$, up to quasi-isomorphism, with the Chevalley--Eilenberg chain complex of $(L_X,0)$. Its bracket differential preserves internal degree and lowers exterior length by one. Together with the Milnor--Moore identification of $A=H_*(\Omega X;\Q)$ with $U(L_X)$, this gives
\[
 H_k(X;\Q)\cong\bigoplus_{p+q=k}\Tor^A_{p,q}(\Q,\Q).
\]
The sum is a direct sum, not just the associated graded of an unspecified filtration. Thus every nonzero $\Tor^A_{p,q}$ with $q>0$ satisfies $1\leq p\leq h(X)-q$. The Euler identity \eqref{euler} shows that all coefficients beyond degree $h(X)-1$ vanish. The sign assertion follows by observing that a negative coefficient requires a nonzero odd-length term, and a positive coefficient a nonzero even-length term. This proves the result.
\end{proof}

For a pointed space $Y$, denote by $T_1(Y^m)$ the subspace of $Y^m$ consisting of tuples in which at least one coordinate is the base point.

\begin{proposition}\label{sharp-example}
For each $N\geq2$, put $m=N+2$ and $X_N=T_1((S^{N+1})^m)$. Then
\begin{align}
 h(X_N)=\dim X_N&=(N+1)^2,\label{fw-dim}\\
 P_{X_N}(t)&=\sum_{j=0}^{N+1}\binom{N+2}{j}t^{j(N+1)},\label{fw-ordinary}\\
 P_{\Omega X_N}(t)^{-1}&=(1-t^N)^{N+2}-t^{N(N+3)}.\label{fw-loop}
\end{align}
In particular $H_*(\Omega X_N;\Q)$ is supported in multiples of $N$, but $X_N$ is not coformal.
\end{proposition}
\begin{proof}
Equip each sphere with its usual two-cell structure. The fat wedge is the subcomplex of the product containing all cells except the top product cell. There are $\binom mj$ cells in degree $j(N+1)$ for $0\leq j\leq m-1$. The cellular differential is zero by the degree gaps. This proves \eqref{fw-dim} and \eqref{fw-ordinary}, and the same cell structure gives simple connectivity.

Write $Y=(S^{N+1})^m$ and let $G$ be the homotopy fibre of the inclusion $i:X_N\to Y$. By Porter's fat-wedge fibre formula \cite{Porter},
\[
 G\simeq\Omega S^{N+1}*\cdots*\Omega S^{N+1}
 \simeq\Sigma^{m-1}\bigwedge_{j=1}^{m}\Omega S^{N+1},
\]
where the first join has $m$ factors. The coordinate inclusions of each sphere into $X_N$, after looping and multiplying in a fixed order, give a homotopy right inverse to $\Omega i$. Therefore
\[
 \Omega X_N\simeq \Omega G\times (\Omega S^{N+1})^m
\]
as spaces. Indeed, multiplication of the looped fibre inclusion with the right inverse induces isomorphisms on homotopy groups by the split long exact sequence of the looped fibration, and the spaces involved are connected and of CW type. We use only a space-level equivalence, not an equivalence of Pontryagin algebras.

Write $G\simeq\Sigma Z$, where $Z=\Sigma^{m-2}\bigwedge_{j=1}^{m}\Omega S^{N+1}$. The tensor algebra description of the homology of a looped suspension (see \cite{FHT}) gives
\[
 \widetilde P_Z(t)=t^{m-2}\left(\frac{t^N}{1-t^N}\right)^m,
 \qquad P_{\Omega G}(t)=\frac{1}{1-\widetilde P_Z(t)}.
\]
Since $m=N+2$, the exponent $mN+m-2$ is $N(N+3)$. Applying the K\"unneth formula to the loop space splitting gives \eqref{fw-loop}. Its reciprocal is a power series in $t^N$, which proves the support assertion.

Finally, $N(N+3)> (N+1)^2$ for $N\geq2$. The highest term of the polynomial in \eqref{fw-loop} is $-t^{N(N+3)}$, since $N(N+3)>N(N+2)$. If $X_N$ were coformal, Lemma~\ref{coformal-obstruction} would give $h(X_N)\geq N(N+3)+1$, contrary to \eqref{fw-dim}. Hence $X_N$ is not coformal.
\end{proof}

\begin{proof}[Proof of Theorem~\ref{main-sharp}]
Proposition~\ref{rigidity-lower} proves the sufficient condition, because $N(N+2)=(N+1)^2-1$. Proposition~\ref{sharp-example} supplies a finite CW-complex at the next integer dimension, with the required sparsity but without coformality. Thus the bound is sharp for both CW dimension and rational homological dimension.
\end{proof}

\begin{remark}
The example shows that the sign obstruction for coformal spaces cannot be extended to arbitrary finite simply connected spaces without a support range or other hypotheses. For $N=2$, the critical example is $T_1((S^3)^4)$, of dimension nine, with inverse loop series $(1-t^2)^4-t^{10}$; for $N=3$, it is $T_1((S^4)^5)$, of dimension sixteen, with inverse loop series $(1-t^3)^5-t^{18}$. These verify the endpoint for both parities of the sparsity parameter. The theorem concerns a uniform dimension bound; it does not assert that every space above the bound is noncoformal.
\end{remark}

\section{The critical Lie model}\label{critical}

We retain $D=(N+1)^2$ and $M=D-1$ throughout the critical classification. The previous dimension argument excludes extra terms strictly below $D$. We now keep the generators in degree $M$ and track their differentials.

All vector spaces are over $\Q$. We use homological grading for differential graded Lie algebras. Write $\Lie(V)$ for the free graded Lie algebra on $V$. We use the standard Quillen correspondence, the identification $U(\Lie(V))=T(V)$, and the natural isomorphism $H(U(L))\cong U(H(L))$ over $\Q$ (see \cite{Quillen,FHT}). A minimal free Lie model $(\Lie(V),d)$ has $dV\subseteq\Lie^{\geq2}(V)$ and $V\cong s^{-1}\widetilde H_*(X;\Q)$ as graded vector spaces.

\begin{lemma}\label{standard}
If $X$ satisfies \eqref{sparse} and $h(X)\leq D$, its minimal Lie model admits a bigrading on the generators
\[
 V=\bigoplus_{p=0}^N\bigoplus_q V_{p,q},\qquad |v|=p+q,
\]
with $q\in N\mathbb Z$, $q\geq(p+1)N$, and differential of bidegree $(-1,0)$. Moreover, $V_N=V_{N,N(N+1)}$, and $d$ is injective on $V_N$.
\end{lemma}
\begin{proof}
Set $B=H_*(\Omega X;\Q)$. The homological bar spectral sequence has $E^2_{j,q}=\Tor^B_{j,q}(\Q,\Q)$ and converges to $H_{j+q}(X;\Q)$. The normalized bar complex implies that a nonzero entry in positive filtration satisfies $q\geq jN$ and $N\mid q$. Choose splittings of the induced filtration on reduced homology and desuspend, putting $p=j-1$. This supplies the indicated generator bigrading, initially without a condition on $d$. The bound $p+q\leq M$ implies $p\leq N$.

For a decomposable word of bracket length $l$ and bidegree $(P,Q)$ we have $Q\geq(P+l)N$. In particular its ordinary degree is at least $(N+1)P+2N$. If it occurs in $dv$ for $v\in V_{p,q}$, then $P+Q=p+q-1$ and $P\equiv p-1\pmod N$. The dimension bound implies $P\leq N-1$. Hence either $P=p-1$, or $p=0$ and $P=N-1$. In the latter case all inequalities are equalities: $|v|=M$, $l=2$, and the factors have minimal possible internal degrees. The same argument applies to the differential of $V_N$. The only possible summands of $V$ in ordinary degree $M$ are $V_{0,M}$ and $V_{N,N(N+1)}$. Their differentials lie in the same subspace
\[
 \sum_{i+j=N-1}[V_{i,(i+1)N},V_{j,(j+1)N}].
\]
On the entire degree-$M$ generator space choose a complement to the kernel of $d$. Assign bidegree $(0,M)$ to the kernel and $(N,N(N+1))$ to its complement. No generator of degree $M$ occurs in any generator differential. Thus this reassignment leaves all other differential components unchanged and gives the asserted bigrading.
\end{proof}

For a bigraded free model write $L_p$ for its auxiliary degree $p$ component, and $H_p^{\rm aux}(L)$ for the corresponding homology (retaining internal grading). By \eqref{sparse}, this homology is zero unless $N\mid p$. Put $A=U(H_0^{\rm aux}(L))$. The projection $L\to(H_0^{\rm aux}(L),0)$ is a differential Lie map. For later use we explain the last-letter filtration and the signs in its associated complexes.

\begin{lemma}\label{last}
Let $D'=T(V)$ have a decomposable differential of bidegree $(-1,0)$, and suppose $V$ has positive internal degrees and nonnegative auxiliary degrees. The augmentation ideal $D'^+$ has a filtration by the auxiliary degree of the final letter. Its spectral sequence has
\[
 E^1_{j,k}=H_k^{\rm aux}(D')\otimes V_j,
\]
with first differential induced by the last-letter expansion of $dV_j$, projected on final letters in $V_{j-1}$ and on auxiliary degree zero homology in the prefix. If $B_k=H_k^{\rm aux}(D')$ and $A=B_0$, the $E^2$ page is the homology in degree $j$ of $B_k\otimes_A P$, where $P_j=A\otimes V_j$ has this projected differential (with the signs specified below).
\end{lemma}
\begin{proof}
To use ordinary chain-complex signs for the auxiliary degree, temporarily change multiplication on $D'$ to
\[
 x*y=(-1)^{q_xp_y}xy\qquad(x\in D'_{p_x,q_x},\ y\in D'_{p_y,q_y}).
\]
This associative multiplication makes $d$ a derivation with sign $(-1)^{p_x}$, and agrees with the original multiplication on auxiliary degree zero. The underlying complex is unchanged. All last-letter complexes and module structures in this proof use this changed multiplication. Thus $D'^+=D'\otimes V$ by multiplication, and $F_j=D'\otimes(\bigoplus_{i\leq j}V_i)$ is a subcomplex: the differential of a final letter of auxiliary degree $i$ contains only final letters of degree at most $i-1$. The quotient $F_j/F_{j-1}$ has differential on the prefix alone. This proves the $E^1$ formula. A component which lowers final-letter auxiliary degree by one has prefix in degree zero. Its homology class gives the indicated $A$-linear differential on $P_j$, with the uniform sign $(-1)^k$ on row $k$. This sign does not change row homology. The construction is natural for augmentation-preserving bigraded maps; the induced map on last-letter complexes uses expansion and projection of prefixes. The filtration converges for bounded generator auxiliary degree, or degreewise when internal degree is bounded below by a positive multiple of auxiliary degree.
\end{proof}

\begin{proposition}\label{low}
For a model as in Lemma~\ref{standard}, $H_0^{\rm aux}(L)=\hh_X$. Moreover, $X$ is coformal if and only if $H_N^{\rm aux}(L)=0$.
\end{proposition}
\begin{proof}
In ordinary degree at most $M$, the only possible positive auxiliary-degree homology comes from auxiliary degree $N$, by sparseness. A decomposable word of auxiliary degree at least $N$ has ordinary degree at least $N(N+3)>M$. The remaining candidates are in $V_N$, on which $d$ is injective. Thus all homology in ordinary degree at most $M$ lies in auxiliary degree zero. Conversely $H_0^{\rm aux}(L)$ is generated by the classes of $V_0$, which are in this ordinary degree range. This proves the first assertion.

If $H_N^{\rm aux}(L)=0$, PBW and sparseness imply that $H_p^{\rm aux}(U(L))=0$ for $1\leq p\leq N$. Suppose $m$ is the least positive auxiliary degree with nonzero homology of $U(L)$. Then $m>N$. For $1\leq j\leq N$ the homology of $F_j/F_{j-1}$ in total auxiliary degree $m$ is zero because $0<m-j<m$. The long exact sequences give a surjection $H_m^{\rm aux}(U(L))\otimes V_0\to H_m^{\rm aux}(U(L))$ by multiplication. This contradicts the existence of a least nonzero internal degree. Thus all positive auxiliary homology vanishes, and the projection onto degree-zero homology proves coformality.

Conversely, if $X$ is coformal, cofibrancy of the minimal Lie model gives a quasi-isomorphism $L\to(H(L),0)$. Each generator has ordinary degree at most $M$, so its image belongs to $H_0^{\rm aux}(L)$ by the first part of the proof. The image of the entire map is therefore in that subalgebra. Surjectivity in homology implies that the positive auxiliary homology vanishes.
\end{proof}

\begin{corollary}\label{sharp}
If $h(X)<D$ and \eqref{sparse} holds, then $X$ is coformal.
\end{corollary}
\begin{proof}
In Lemma~\ref{standard} there are no generators of auxiliary degree $N$. If $m$ is the first positive auxiliary degree with nonzero enveloping homology, sparseness implies $m\geq N$. The same last-letter argument, now with $j\leq N-1$, gives the contradiction used in Proposition~\ref{low}.
\end{proof}

\section{Truncations of bigraded Lie resolutions}\label{trunc}
We prove an algebraic result independently of the topological dimension restriction. Let $\hh$ be a positive graded Lie algebra of finite type and let
\[
 R=(\Lie(W),d)\longrightarrow(\hh,0)
\]
be its bigraded minimal Lie resolution. Such resolutions are standard; see \cite{FFM}, Theorem 3.1, for the bigraded construction in the complete setting. In the present positive grading completion is unnecessary degreewise. Equivalently, one can construct the resolution by choosing minimal homogeneous generators of $\hh$, then adding generators to kill the positive auxiliary homology successively, using representatives of minimal generators over $H_0^{\rm aux}$. The resulting differential is decomposable and lowers auxiliary degree by one. We use $W_{p,q}$ in ordinary degree $p+q$; the resolution has $H_0^{\rm aux}(R)=\hh$ and $H_p^{\rm aux}(R)=0$ for $p>0$.

Applying Lemma~\ref{last} to $U(R)$, its $E^1$ page is supported in row $k=0$. Consequently $P_j=A\otimes W_j$, augmented by $P_0\to A\to\Q$, is a free resolution of $\Q$ (the free module $A$ is in resolution degree zero and $P_j$ in degree $j+1$). It is minimal since every prefix in the differential has positive internal degree. In particular
\begin{equation}\label{torW}
 W_{p,q}\cong\Tor^A_{p+1,q}(\Q,\Q).
\end{equation}
For positive internal grading this construction and the last-letter spectral sequence are degreewise finite: the normalized bar support bound on Tor gives $q\geq p+1$ in \eqref{torW}; alternatively the successive resolution construction gives this bound by induction. If $\hh$ is supported in $N\mathbb Z$, the normalized bar complex gives the stronger $q\geq(p+1)N$, $q\in N\mathbb Z$.

\begin{theorem}\label{period}
Let $n\geq2$ and set $L=R_{\leq n}=(\Lie(W_0\oplus\cdots\oplus W_n),d)$. Put $A=U(\hh)$ and $C=\Syz_A^{n+2}(\Q)$. Then $H_p^{\rm aux}(L)=0$ unless $n\mid p$. Furthermore
\[
 H(L)\cong\hh\ltimes\Lie(s^nC),
\]
with the indicated auxiliary degrees $0$ and $n$ on the respective generating spaces and with the suspended action of $\hh$ on $s^n C$.
\end{theorem}
\begin{proof}
Truncation does not affect homology in auxiliary degrees $0,\ldots,n-1$, since all chains and boundaries there involve generators of degree at most $n$. Write $D'=U(L)$, $B_k=H_k^{\rm aux}(D')$, and $I=\bigoplus_{p>0}H_p^{\rm aux}(L)$. The Lie algebra $H(L)$ is the semidirect product of $\hh$ and $I$. PBW yields a multiplication isomorphism $U(I)\otimes A\to H(D')$ of right $A$-modules. This remains true with the changed multiplication of Lemma~\ref{last}, since the right factor has auxiliary degree zero. Each $B_k$ is thus a free right $A$-module.

The truncated complex $P_{\leq n}$, with $P_j=A\otimes W_j$, has homology $A^+$ at zero, $C$ at $n$, and zero elsewhere, because the full complex is a resolution. By Lemma~\ref{last} and right freeness, the $E^2$ page of the last-letter spectral sequence is
\begin{equation}\label{two}
 E^2_{j,k}=\begin{cases}
 B_k\otimes_A A^+&j=0,\\
 B_k\otimes_A C&j=n,\\
 0&0<j<n.
 \end{cases}
\end{equation}
Suppose $m$ is the least positive auxiliary degree not divisible by $n$ for which $B_m\ne0$. In total degree $m$, the term with $j=n$ is zero by minimality of $m$ (or because $m<n$). The abutment $B_m$ is therefore the image of the edge map from $H_m(F_0)=B_m\otimes W_0$. That map is multiplication. Positive internal degrees contradict its surjectivity by considering the least internal degree of $B_m$. Thus $B_k=0$ for $n\nmid k$, and PBW gives the same statement for Lie homology.

The only possible higher differential in \eqref{two} has bidegree $(-n,n-1)$. Its target row is zero whenever its source row is nonzero. Thus $E^2=E^\infty$. For $m=kn>0$ the top-column edge map $e_m$ induces an isomorphism
\begin{equation}\label{edge}
 B_m/(B_m A^+)\xrightarrow{\cong} B_{m-n}\otimes_A C.
\end{equation}
Indeed, the bottom-column image is the image of multiplication $B_m\otimes W_0\to B_m$, namely $B_m A^+$; the other columns have zero associated graded. The top-column edge map is obtained by taking the final $W_n$ component of a representative and passing to homology. In particular, under the changed multiplication, $e_m(bx)=b*e_n(x)$ for $b\in B_{m-n}$, $x\in B_n$, where the right hand side means multiplication in the prefix. This follows directly by expanding the product of closed representatives by its last letter.

By PBW the quotient on the left of \eqref{edge} identifies with $U(I)_m$. At $m=n$, this is exactly $I_n$, and $e_n$ identifies it with $C$ in internal degree, hence with $s^n C$ in ordinary degree. For $m=kn$, the right side of \eqref{edge} identifies with $U(I)_{(k-1)n}\otimes C$. The preceding product compatibility says that multiplication $U(I)_{(k-1)n}\otimes I_n\to U(I)_{kn}$ is an isomorphism (the change of multiplication contributes only homogeneous signs). Induction shows that $T(I_n)\to U(I)$ is an isomorphism in the original multiplication. Since the map is induced by primitive elements, PBW identifies $I$ with the free Lie algebra on $I_n$.

Finally, for $a\in\hh$ and $x\in I_n$, the class of $ax$ modulo $B_n A^+$ equals the class of $[a,x]$. Under the changed multiplication the action of $a$ on this quotient differs from the original one by $(-1)^{n|a|}$. Therefore the original adjoint action is the suspension action on $s^n C$. This proves the asserted semidirect product, including its grading and signs.
\end{proof}

\section{Proof of the realization and classification theorems}\label{class}
We first establish that the model of a space at the critical dimension is precisely a truncation of a bigraded resolution. This also establishes the necessity of admissibility.
\begin{proposition}\label{compare}
For $X\in\mathscr X_N$, let $L$ have the standard bigrading of Lemma~\ref{standard}, and set $\hh=H_0^{\rm aux}(L)$ and $A=U(\hh)$. Then $\hh$ is admissible, and $L\cong R_{\leq N}(\hh)$ as bigraded differential Lie algebras.
\end{proposition}
\begin{proof}
Write $D'=U(L)$ and $J=\ker(D'\to A)$. With the changed multiplication as above, the quotient is a chain algebra map, and $H_p^{\rm aux}(J)=0$ for $p<N$. In degree $N$, $H_N^{\rm aux}(J)\cong B_N=H_N^{\rm aux}(D')$. The last-letter expansion gives a short exact sequence of complexes
\begin{equation}\label{ses}
 0\longrightarrow J\otimes V\longrightarrow D'^+
 \longrightarrow A\otimes V\longrightarrow0,
\end{equation}
where the differentials are those induced by the expansion, not merely tensor product differentials. The quotient is $P_j=A\otimes V_j$ with the projected differential. On $J\otimes V$, filter by the auxiliary degree of the last letter. Its successive quotients are $J\otimes V_j$, with differential on the prefix alone. They have zero homology in total auxiliary degree less than $N$. In degree $N$, only $j=0$ can contribute; hence the map $H_N^{\rm aux}(J)\otimes V_0\to H_N^{\rm aux}(J\otimes V)$ is onto. The long exact sequence of \eqref{ses} gives exactness of the augmented $P$ complex below its top term and identifies
\begin{equation}\label{kernel}
 C_L=\ker(P_N\to P_{N-1})\cong B_N/(B_N A^+).
\end{equation}
The identification uses the left action for the changed multiplication. In particular the action agrees with the suspended adjoint action after the degree shift as in Theorem~\ref{period}.

Every differential of the augmented complex has coefficients in $A^+$ by decomposability. To see that it is the beginning of a minimal resolution, it remains to check $C_L\subseteq A^+\otimes V_N$. All of $V_N$ has internal degree $N(N+1)$. In auxiliary degree $N$, any decomposable word has internal degree at least $N(N+2)$; the linear part at the lower degree has injective differential by Lemma~\ref{standard}. Consequently $B_N$ vanishes in internal degrees below $N(N+2)$. Equation \eqref{kernel} proves the required containment. Extending by minimal homogeneous free covers of successive kernels now gives a minimal resolution. Therefore
\begin{equation}\label{torV}
 V_{p,q}\cong \Tor^A_{p+1,q}(\Q,\Q)\qquad(0\leq p\leq N).
\end{equation}
The generator dimension bound gives admissibility.

Choose a bigraded minimal resolution $R(\hh)=(\Lie(W),d)\to\hh$. Construct a bigraded map $f:L\to R(\hh)$ lifting the projection to $\hh$. On $V_0$ choose homogeneous lifts; on $V_p$, choose a primitive for $f(dv)$ using exactness of $R$ in positive auxiliary degree, or its augmentation kernel if $p=1$. The map lands in $R_{\leq N}$. It induces a comparison of the two augmented free $A$-module complexes by last-letter expansion followed by projection of the prefixes to $A$. This comparison commutes with the differentials, by the chain-map property of $f$ and the construction of \eqref{ses}. It lifts the identity of the trivial module. Both complexes extend to minimal resolutions, so the comparison extends to those resolutions by projectivity and exactness. After tensoring with $\Q$ it is an isomorphism in every displayed degree, by the comparison theorem for projective resolutions. This tensor map is exactly the linear part $V_{p,q}\to W_{p,q}$ of $f$. A graded map of free positively graded Lie algebras inducing an isomorphism on indecomposables is an isomorphism, by induction in ordinary degree. Thus $f$ is the required differential Lie isomorphism.
\end{proof}

\begin{proof}[Proof of Theorem~\ref{main}]
Necessity follows from Propositions~\ref{low} and \ref{compare}. Conversely let $\hh$ be admissible. By \eqref{torW} its truncated model $R_{\leq N}(\hh)$ has finitely many generators, all of ordinary degree at most $M$ and at least $N$. Theorem~\ref{period} and the internal-degree support of $W$ show that its homology is supported in ordinary degrees divisible by $N$. The model is realized by a finite $N$-connected CW complex: proceed in increasing ordinary generator degree, attaching a cell of dimension $|w|+1$ along a representative of an integral multiple of the rational homotopy class of the cycle $dw$. A change of scale of the new generator gives the prescribed rational differential. This construction uses the usual Lie model for cell attachment \cite{FHT}, and all terms of $dw$ involve generators of strictly smaller ordinary degree. Thus the resulting rational model is the prescribed free model, and its CW dimension is at most $D$.

The auxiliary-degree $N$ generators of this truncated resolution have injective differential: a nonzero linear cycle would survive in the full resolution since its differential is decomposable, contrary to acyclicity in positive auxiliary degrees. Proposition~\ref{low} therefore identifies the intrinsic low-degree Lie algebra of this realization with $\hh$. Uniqueness follows from Proposition~\ref{compare} and the Quillen correspondence. The same comparison argument applied to two full minimal resolutions proves independence of the choice of resolution.

It remains to establish finite data determinacy. Let $T$ be the quotient of $\gLie_X$ by degrees greater than $M$. By Proposition~\ref{low}, it is the same quotient of $\hh_X$. Admissibility and \eqref{torW} give a presentation of $\hh_X$ on generators of degree at most $M$ with defining Lie relations of degree at most $N(N+1)$. Indeed, these are the generators of $W_0$ and the differentials of $W_1$. Define
\[
 E(T)=\Lie(T)/\langle [x,y]_{\Lie(T)}-[x,y]_T:
 x,y\text{ homogeneous},\ |x|+|y|\leq M\rangle.
\]
The natural map $E(T)\to\hh_X$ is an isomorphism. To verify this, send a chosen minimal generating space of $\hh_X$ to its image in $T\subseteq E(T)$. Every defining relation has degree at most $M$, so its iterated brackets agree in $E(T)$ with their evaluation in $T$, hence vanish. This defines a reverse map. Each homogeneous element of $T$ is a linear combination of iterated brackets of these generators of its own degree, so the reverse map is inverse on all generators of $E(T)$. The finite truncation therefore determines $\hh_X$, and the established bijection gives the result.
\end{proof}

\begin{proof}[Proof of Theorem~\ref{obmain}]
By Proposition~\ref{compare} and Theorem~\ref{period}, the Lie algebra has the form \eqref{semimain}. Equation \eqref{kernel} identifies the obstruction module intrinsically with the $(N+2)$nd syzygy in the minimal resolution of $\Q$ over $A$. Proposition~\ref{low} shows that it vanishes exactly when $X$ is coformal. For a connected positively graded algebra, minimal graded free resolutions exist by taking successive homogeneous free covers; thus this vanishing is equivalent to $\pd_A\Q\leq N+1$, or to $\Tor^A_{N+2}(\Q,\Q)=0$. The assertion about pairs follows from Theorem~\ref{main}.
\end{proof}

\section{Intrinsic obstruction modules and attaching classes}\label{intrinsic}
Let $X\in\mathscr X_N$, put $\hh=\hh_X$, $A=U(\hh)$ and $C=\Syz_A^{N+2}(\Q)$. Theorem~\ref{obmain} determines $C$ as a graded left $A$-module, rather than just as a graded vector space. In this section we identify its minimal generators directly in the homotopy Lie algebra, and give a geometric description of these generators. Throughout, suspension of a module has the sign convention preceding Theorem~\ref{obmain}.

\begin{theorem}\label{essential}
The isomorphism class of the obstruction module is independent of the standard bigrading of the minimal Lie model. Furthermore there is a graded vector space isomorphism
\begin{equation}\label{relative}
 \frac{\gLie_X}{\hh+[\gLie_X,\gLie_X]}
 \cong s^N\Tor^A_{N+2}(\Q,\Q).
\end{equation}
In particular $X$ is coformal if and only if the quotient on the left is zero.
\end{theorem}
\begin{proof}
For any standard bigrading, Proposition~\ref{low} identifies the auxiliary-degree-zero homology with the same intrinsically defined subalgebra $\hh\subseteq\gLie_X$. Proposition~\ref{compare} identifies the kernel of the top differential of the last-letter complex with $\Syz_A^{N+2}(\Q)$. Minimal graded free resolutions over a connected positively graded algebra are unique up to graded chain isomorphism. Hence the resulting kernels are isomorphic as graded left $A$-modules. This assertion concerns their isomorphism types; it does not assert that a particular isomorphism between two choices is canonical.

By Theorem~\ref{obmain}, choose a decomposition $\gLie_X=\hh\ltimes I$ with $I=\Lie(s^NC)$. In this decomposition the intersection of $I$ with $\hh+[\gLie_X,\gLie_X]$ is $[\hh,I]+[I,I]$. Passing first to $I/[I,I]$ gives $s^NC$ with the suspended adjoint module action. Since $A^+$ is generated by $\hh$, the remaining quotient is $s^N(C/A^+C)$. A minimal free cover of the syzygy $C$ is the term in resolution degree $N+2$ of the minimal resolution of $\Q$. Tensoring that cover with the trivial right module yields $C/A^+C\cong\Tor^A_{N+2}(\Q,\Q)$. This proves \eqref{relative}. If this quotient vanishes, positive internal grading implies $C=0$ by considering a nonzero element of least degree. The converse follows immediately from Theorem~\ref{obmain}.
\end{proof}

\begin{proposition}\label{attach}
Let $R=(\Lie(W),d)\to\hh$ be a bigraded minimal Lie resolution and $L=R_{\leq N}$. For $w\in W_{N+1,q}$, the cycle $dw\in L_{N,q}$ represents a rational attaching class in degree $q+N+1$ of the space. Under \eqref{relative}, the classes of these cycles induce an isomorphism
\[
 s^NW_{N+1}\xrightarrow{\cong}
 \gLie_X/(\hh+[\gLie_X,\gLie_X]).
\]
In particular a basis of $W_{N+1}$ gives a minimal set of generators of the first positive auxiliary-degree Lie homology as a module over $\hh$.
\end{proposition}
\begin{proof}
Since the differential lowers auxiliary degree by one, $dw$ belongs to $L$, and $d^2w=0$. Its ordinary degree is $q+N$. In the full last-letter resolution, the differential of $1\otimes w$ is obtained by expanding $dw$ with respect to its final letter and projecting its prefix to $A$. Hence the edge map $e_N$ of \eqref{edge} takes $[dw]$ to the image of $1\otimes w$ under $P_{N+1}\to P_N$. The image of this map is $C$. Minimality of the full resolution implies that $W_{N+1}\to C/A^+C$ is an isomorphism. Equations \eqref{edge} and \eqref{relative}, with the suspension action, prove the assertion. The usual cell-attachment interpretation of a free Lie model identifies a cycle of degree $q+N$ with a rational attaching map from a sphere of dimension $q+N+1$. If the set of generators in a layer is infinite, this statement is understood degreewise. The minimal generation claim follows from positive grading.
\end{proof}

The attaching classes in Proposition~\ref{attach} are the first omitted relations in the full Lie resolution. They are not asserted to be classical higher Whitehead products in every space: such an identification requires a specified extension over a fat wedge. Section~\ref{examples} gives a family for which this geometric description is explicit.

\begin{corollary}\label{stability}
The positive auxiliary-degree ideal of $\gLie_X$ has no nonzero element in ordinary degree less than $N(N+3)$. Let $Y$ be the coformal rational space modeled by $\hh$. The inclusion of the truncated resolution into the full resolution induces a rational map $X_{\Q}\to Y$ that is an isomorphism on rational homotopy groups through degree $N(N+3)$. Both the lower bound on the extra Lie classes and this stability range are sharp.
\end{corollary}
\begin{proof}
The normalized bar complex for $A$ has no term in resolution degree $N+2$ below internal degree $N(N+2)$. Hence $C/A^+C$, and by positive grading $C$ itself, vanish below that degree. Theorem~\ref{obmain} implies the claimed bound on the free ideal. The map to the full resolution induces the projection onto $\hh$ on homology, so its kernel is precisely this ideal. Desuspending the homotopy grading gives the asserted range. Sharpness follows from Example~\ref{fat} below.
\end{proof}

\section{Numerical invariants and examples}\label{examples}
Let $\hh$ be admissible and write $X_{\hh}$ for its unique rational realization, $A=U(\hh)$, $C=\Syz_A^{N+2}(\Q)$, and $\beta_{j,q}=\dim\Tor^A_{j,q}(\Q,\Q)$. If $P$ denotes a Hilbert series with the internal grading on $A$ and $C$, the preceding results yield the following formulas.
\begin{corollary}\label{series}
\begin{align*}
 P_{X_{\hh}}(t)&=1+\sum_{j=1}^{N+1}\sum_q\beta_{j,q}t^{j+q},\\
 P_{\Omega X_{\hh}}(t)&=\frac{P_A(t)}{1-t^NP_C(t)}.
\end{align*}
The minimum CW dimension of a finite realization of this rational homotopy type is the maximum of $j+q$ for which $\beta_{j,q}\ne0$, $1\leq j\leq N+1$ (zero for the trivial type). Also $C_q=0$ for $q<N(N+2)$, and $C\ne0$ implies $h(X_{\hh})=D$.
\end{corollary}
\begin{proof}
The ordinary series follows from \eqref{torW} and the minimal Lie model. The loop series follows by PBW from \eqref{semimain}. The finite cell construction in the proof of Theorem~\ref{main} realizes the homological dimension, which is a lower bound for any CW dimension. The support bound on $C$ follows from $C\subseteq A^+\otimes W_N$ and $W_N=W_{N,N(N+1)}$. If $C\ne0$ then $W_N\ne0$, giving nonzero homology in degree $D$.
\end{proof}

Put $v_p(t)=\sum_q\beta_{p+1,q}t^q$ and $Q_V(t)=1+\sum_{p=0}^N(-1)^{p+1}v_p(t)$. The Euler characteristic of the initial segment of the minimal resolution gives
\[
 P_C(t)=(-1)^{N+1}(P_A(t)Q_V(t)-1).
\]
Consequently
\begin{equation}\label{inverse}
 P_{\Omega X_{\hh}}(t)^{-1}=(1+(-1)^{N+1}t^N)P_A(t)^{-1}
 -(-1)^{N+1}t^N Q_V(t).
\end{equation}
These identities are formal power series identities, without an assumption of rationality of $P_A$.

The syzygy description also gives the full minimal resolution of $C$ by taking the tail of that of the trivial module. In particular dimension shifting yields
\[
 \Tor_i^A(\Q,C)\cong\Tor_{N+2+i}^A(\Q,\Q)\quad(i\geq0).
\]
For $i=0$ this uses minimality of the free resolution. The groups specify the numbers and degrees of generators in that resolution, not its differential matrices. The module itself is specified by the syzygy, not just these numerical invariants.

\begin{example}[Partial products of wedges of spheres]\label{partial}
Let $m\geq1$, let $a_i\geq1$, and take $U_i=\Q^{a_i}[N]$. Set $\hh=\bigoplus_{i=1}^m\Lie(U_i)$. Then $A=\bigotimes_i T(U_i)$, with graded tensor product signs. Each factor has a length-one minimal resolution of the trivial module. Their tensor product gives a minimal resolution over $A$ with term
\[
 F_j=A\otimes\bigoplus_{|J|=j}\bigotimes_{i\in J}U_i.
\]
All generators of $F_j$ have internal degree $jN$, proving admissibility. The corresponding space can be taken to be the union of coordinate subproducts of at most $N+1$ factors in $\prod_iY_i$, where $Y_i=\bigvee^{a_i}S^{N+1}$. To justify the identification, the product has a coformal Lie model with homology $\hh$ and a bigraded minimal model with generators precisely in bidegrees $(j-1,jN)$, one for each product cell. Its CW skeleton through dimension $D$ has a compatible free Lie model obtained by retaining exactly these generators for $j\leq N+1$, by the cell-attachment model theorem. More explicitly, use the natural formal cochain models of the wedges of spheres, with their augmentation maps to the basepoint. Tensor products give compatible models of the coordinate subproducts; the restriction maps are surjective and their inverse limit is the cohomology algebra of the partial product with zero differential. The inverse limit models the union by the polynomial-forms gluing theorem (or successive pullbacks along surjective models). Dualizing this finite-dimensional coalgebra and applying the Lie cobar construction gives a compatible free Lie model, with generators indexed by nonempty product cells and differential given by the reduced coproduct. The number of occupied coordinates minus one is the auxiliary degree. The full product has zero positive auxiliary-degree homology: it is a product of coformal wedges of spheres, and its Lie cobar model maps to $\hh$ by sending all generators except the one-coordinate generators to zero. The induced map on ordinary homology is an isomorphism since it induces the identity on the coordinate homotopy Lie algebras. This realizes the required compatible truncation. Thus the skeleton realizes the truncation of the product resolution. The classification theorem identifies its rational type.

If $m\leq N+1$, the space is the whole product and $C=0$. If $m\geq N+2$, $C$ has a minimal free resolution
\[
 0\to F_m\to\cdots\to F_{N+2}\to C\to0.
\]
It follows that $\pd_A C=m-N-2$ and the number of minimal generators of $C$ is $\sum_{|J|=N+2}\prod_{i\in J}a_i$. In particular obstruction modules of arbitrarily large finite projective dimension occur at the same critical dimension $D$.
Writing $b_j=\sum_{|J|=j}\prod_{i\in J}a_i$, the tail of the tensor product resolution gives the complete series
\[
 P_C(t)=\frac{\sum_{j=N+2}^m(-1)^{j-N-2}b_jt^{jN}}
 {\prod_{i=1}^m(1-a_it^N)}.
\]
The minimal generators are indexed by a subset $J$ of $N+2$ coordinates and a choice of one sphere in each of those coordinates. The corresponding characteristic map of the product cell has boundary in the partial product. By the definition of a higher Whitehead product using the fat wedge of these spheres, this boundary map represents the specified higher Whitehead product of the coordinate inclusions. Its Lie model is the differential of the omitted generator of bidegree $(N+1,N(N+2))$. Proposition~\ref{attach} therefore identifies precisely these standard representatives, up to orientation, with the minimal obstruction generators. No assertion about the indeterminacy of the full higher Whitehead product set is needed.

For instance, if $m=N+3$, $a_i=1$ and $N$ is even, the tail of the Koszul resolution gives the single minimal module relation
\[
 \sum_{i=1}^{N+3}(-1)^{i-1}x_i c_{J\setminus\{i\}}=0,
 \qquad J=\{1,\ldots,N+3\},
\]
where $c_K$ denotes the generator corresponding to the omitted product cell on $K$. In this case the presentation is $0\to A[-(N+3)N]\to A[-(N+2)N]^{N+3}\to C\to0$; the displayed relation and its $A$-multiples are all relations. For odd $N$ the tensor product resolution, with graded signs, gives the corresponding presentation. Here $A[-q]$ denotes a copy of $A$ with generator of internal degree $q$.
\end{example}

\begin{example}[The sharp dimension and the first obstruction degree]\label{fat}
In Example~\ref{partial} take $m=N+2$. The partial product is the fat wedge. Here $C\cong A\otimes U_1\otimes\cdots\otimes U_{N+2}$, a free module of rank $\prod_i a_i$, generated in internal degree $N(N+2)$. Therefore
\[
 P_{\Omega X}(t)^{-1}=
 \prod_{i=1}^{N+2}(1-a_it^N)-\Big(\prod_{i=1}^{N+2}a_i\Big)t^{N(N+3)}.
\]
For $a_i=1$ for every $i$, this gives $C\cong A[-N(N+2)]$. If $e_J$ denotes the top generator of the tensor product resolution and $J=\{1,\ldots,N+2\}$, a generator in the kernel of the truncated resolution is $c=d_F e_J$, where $d_F$ denotes its module differential. For even $N$ this reads
\[
 c=\sum_{i=1}^{N+2}(-1)^{i-1}x_i e_{J\setminus\{i\}}.
\]
For odd $N$ the same expression is interpreted with the signs of the graded tensor product differential. The top differential is injective, so $c$ freely generates $C$. In particular
\[
 P_C(t)=\frac{t^{N(N+2)}}{(1-t^N)^{N+2}}
 =\sum_{k\geq0}\binom{N+k+1}{N+1}t^{N(N+2+k)}.
\]
The corresponding standard higher Whitehead product of the $N+2$ sphere inclusions lies in $\pi_{N(N+3)+1}(X)\otimes\Q$. It is nonzero, and its iterated adjoint translates by $\hh$ form the first positive auxiliary-degree Lie homology, a suspended free $A$-module of rank one. The nonzero obstruction proves noncoformality at dimension $D$, and its lowest generator gives a Lie homotopy class in degree $N(N+3)$. Thus both the dimension bound in Corollary~\ref{sharp} and the obstruction-degree bound in Corollary~\ref{series} are sharp. The fat wedge loop-space calculation also follows from the classical homotopy fiber description of Porter \cite{Porter}: the fiber of the inclusion into the product is the join of the $N+2$ loop spaces of the factors, and the looped inclusion has a right homotopy inverse by multiplying the coordinate loop inclusions. This gives an independent check of the series formula.
\end{example}

\begin{example}
For $N=2$ and $a_i=1$ in Example~\ref{partial}, $A=\Q[x_1,\ldots,x_m]$ with $|x_i|=2$. The admissible Lie algebra is abelian, concentrated in degree two. Its unique realization has ordinary Poincar\'e polynomial
\[
 1+mt^3+\binom m2t^6+\binom m3t^9.
\]
For $m\geq4$ the obstruction module is the fourth syzygy of the Koszul resolution and has projective dimension $m-4$. For $m=4$ it is free on one generator in internal degree eight. Thus the extra free Lie ideal begins in ordinary degree ten, corresponding to a rational homotopy class of the space in degree eleven.
\end{example}

\section{Coformality at the dimension bound}\label{optimal}
We return to the moduli problem of Section~1. The critical classification used the subalgebra generated through degree $(N+1)^2-1$. In the applications below the homological dimension itself lies strictly below the threshold. We first verify this directly for realizations at the bound of Corollary~\ref{dimension}.

\begin{corollary}\label{general-opt-coformal}
Let $N\geq2$ and let $Q(u)=1+\sum_{i=1}^d q_iu^i$ be an integral polynomial of degree $d\leq N+1$.
Every finite simply connected realization $X$ of $Q(t^N)^{-1}$ is coformal if its dimension attains the lower bound
\[
\dim X=\begin{cases}
dN+1,& q_d<0,\\[2pt]
dN+2,& q_d>0.
\end{cases}
\]
\end{corollary}
\begin{proof}
Since $Q(0)=1$, the series $Q(t^N)^{-1}$ belongs to $\Q[[t^N]]$. Consequently $H_i(\Omega X;\Q)=0$ if $N\nmid i$. The inequalities $d\leq N+1$ and $N\geq2$ give
\[
 h(X)\leq\dim X\leq dN+2\leq N(N+1)+2\leq (N+1)^2-1.
\]
Theorem~\ref{main-sharp} applies.
\end{proof}

\section{Structure of optimal quadratic and cubic models}\label{sec:structure}
Put $F(t)=Q(t^N)$, where $N\geq2$ and
\[
 Q(u)=1-au+bu^2+cu^3.
\]
In the cubic case $c\ne0$; in the quadratic case we take $c=0$ and $b\ne0$. Throughout the section we consider spaces at the dimension bound in Corollary~\ref{dimension}. The classification below is conditional on existence at that bound; our constructions establish existence for the Perron polynomials in Theorem~\ref{main-card}.

\begin{proposition}\label{structure}
Suppose $X$ is a finite simply connected CW-complex realizing $F^{-1}$ in dimension at most $3N+2$. Then its minimal Quillen model can be written in the form
\begin{equation}\label{model}
 (\Lie(U\oplus W\oplus T\oplus Z_2\oplus Z_3),\partial),
\end{equation}
where the degrees of $U,W,T,Z_2,Z_3$ are respectively $N,2N,3N,2N+1,3N+1$, and
\begin{equation}\label{dmodel}
 \begin{split}
 &\partial U=\partial W=\partial T=0,\qquad
 \partial Z_2\subseteq\Lie^2(U),\\
 &\partial Z_3\subseteq\Lie^3(U)\oplus[U,W].
 \end{split}
\end{equation}
Here $\Lie^j(U)$ denotes the subspace of bracket length $j$. The whole family of relations is inert. If
\[
 \dim U=a,\quad \dim W=w,\quad\dim T=v,\quad\dim Z_2=r,\quad\dim Z_3=s,
\]
then
\begin{equation}\label{counts}
 r-w=b,\qquad s-v=c.
\end{equation}
In particular $X$ is coformal. A generator space is zero if its degree plus one exceeds the dimension of $X$.
\end{proposition}
\begin{proof}
The series $F^{-1}$ belongs to $\Q[[t^N]]$, so the loop homology is supported in multiples of $N$. By Lemma~\ref{bar} the only possible degrees of positive rational homology are those in \eqref{homdeg}. The generating space of the minimal Lie model is the desuspension of this homology. For a decomposable element, the smallest possible degree is $2N$. Thus the differentials on $U$ and $W$ vanish. The only decomposable degree $2N$ part is $\Lie^2(U)$. In degree $3N-1$ there is no decomposable element: the possible sums of degrees of at least two generators below $3N$ are multiples of $N$, and a summand in degree $2N+1$ together with another summand has degree at least $3N+1$. The assumption $N\geq2$ is used here. Hence $\partial T=0$. In degree $3N$, the only decomposable parts are $\Lie^3(U)$ and $[U,W]$, proving \eqref{dmodel}.

The enveloping complex of \eqref{model} computes $H_*(\Omega X;\Q)$. Apply Lemma~\ref{inert-sparse} to the closed generating space $U\oplus W\oplus T$ and the remaining generators $Z_2\oplus Z_3$. Inertia and coformality follow. Formula \eqref{inert-series} now gives
\[
 F(t)=1-(\dim U)t^N+(r-w)t^{2N}+(s-v)t^{3N},
\]
from which all the assertions concerning dimensions follow.
\end{proof}

We next describe the relation spaces, including the identifications needed for a complete orbit description. Let
\begin{equation}\label{K}
 S=\partial Z_2\subseteq\Lie^2(U),\qquad
 K_S=\Lie^3(U)/[U,S],\qquad M=[U,W]\cong U\otimes W.
\end{equation}
The last identification uses $[u,w]$ as the image of $u\otimes w$; there is no relation between the two distinct generating spaces. Let
\begin{equation}\label{R}
 R=\im\big(Z_3\xrightarrow{\partial}\Lie^3(U)\oplus[U,W]
 \longrightarrow K_S\oplus M\big).
\end{equation}
The first map onto $S$ and the map from $Z_3$ onto $R$ are injective. Indeed, a linear dependence among the images in $S$ would give a cycle in auxiliary degree one and internal degree $2N$. A linear dependence modulo $[U,S]$ in \eqref{R} would give a cycle of auxiliary degree one and internal degree $3N$, by adding to a nonzero element of $Z_3$ a sum of brackets in $[U,Z_2]$. The signs of this correction are absorbed into the coefficients since $\partial[U,Z_2]=[U,S]$ as subspaces. In either degree there are no elements of auxiliary degree two, whose internal degree is at least $4N$. Thus the cycle could not be a boundary. This contradicts inertia, proving $\dim S=r$ and $\dim R=s$.

For fixed dimensions, call a pair $(S,R)$ admissible if bases of $S$ and lifts of a basis of $R$ define an inert model of the form \eqref{model}. This is independent of those choices: changing a lift by $[U,S]$ is accomplished by adding a bracket in $[U,Z_2]$ to a generator of $Z_3$, which defines an invertible triangular change of generators. Such changes preserve the quasi-isomorphism property in \eqref{projection}.

\begin{theorem}\label{orbits}
Let $N\geq2$. In the cubic case, the rational types attaining the dimension bound are in bijection with the orbits of admissible pairs
\[
 S\in\Gr_r(\Lie^2(U)),\qquad R\in\Gr_s(K_S\oplus[U,W]),
\]
with $\dim U=a$, $w=r-b\geq0$ and $v=s-c\geq0$. The union is over the nonnegative integers $r,s$ satisfying the indicated dimension restrictions. In particular, $s=0$ if $c<0$ and the dimension is $3N+1$. The group identifying pairs is the group induced by graded free Lie automorphisms on $U,W$, of the form
\begin{equation}\label{aut}
 u\longmapsto g(u),\qquad w_0\longmapsto h(w_0)+f(w_0),
\end{equation}
where $g\in\GL(U)$, $h\in\GL(W)$, and $f:W\to\Lie^2(U)$ is linear. If $W=0$ only $g$ is present. In the quadratic case with positive $b$, the orbit description reduces to
\begin{equation}\label{quadorbits}
 \M(F)\cong\bigsqcup_{r=b}^{\lfloor a^2/4\rfloor}\I_{a,r}^{(N)}/\GL(U),
\end{equation}
where $\I_{a,r}^{(N)}$ is the set of $r$-dimensional inert relation subspaces of $\Lie^2(U)$, and $\dim U=a$, concentrated in degree $N$.
\end{theorem}
\begin{proof}
All models in Proposition~\ref{structure} are determined up to isomorphism by their generating spaces and differentials. In degree $N$ a graded isomorphism must be linear on $U$. In degree $2N$ its restriction to $W$ has the form in \eqref{aut}; these are all possible decomposable corrections in that degree. In degree $2N+1$ its restriction to $Z_2$ is linear, since no decomposable words of this degree occur when $N\geq2$. In degree $3N+1$ its restriction to $Z_3$ is linear on indecomposables, with a possible decomposable correction in $[U,Z_2]$ and no other possible correction. Corrections on $T$ do not affect either family of relations. It follows that an isomorphism induces the specified action on $S$ and $R$.

Conversely, suppose $S,R$ and $S',R'$ are in the same orbit. Choose linear isomorphisms on $Z_2,Z_3$ that realize the action on their respective image subspaces. Any difference between the transformed differentials on $Z_3$ and the target lifts lies in $[U,S']$, and is removed by adding an element of $[U,Z'_2]$ to the image of each generator. Together with any linear isomorphism on $T$, this defines an isomorphism of differential Lie algebras: it commutes with the differential by construction and has invertible linear part. Minimal Lie model uniqueness now identifies the rational homotopy types. The Betti numbers distinguish different dimension data $(r,s)$.

For existence, start with a wedge of spheres corresponding to $U,W,T$. Attach cells for $Z_2$ and $Z_3$ along maps represented rationally by the given Lie words in the closed generators. The homotopy Lie algebra of the wedge is free. Each rational attaching class can be multiplied by a nonzero integer to obtain an actual integral homotopy class; the multiplier is absorbed by rescaling the corresponding rational cell generator. The usual cellular Lie model of the resulting finite $N$-connected CW-complex is \eqref{model}. Formula \eqref{inert-series} gives the prescribed series, and the degree restrictions place the CW dimension at the bound. Corollary~\ref{dimension} proves optimality.

In the positive quadratic case there are no $T$ and $Z_3$, and the relation space $S$ is inert in $\Lie(U)$. Indeed, the enveloping complex on $U,Z_2$ is a direct tensor-word summand of the larger free product with the tensor algebra on the closed space $W$, or equivalently a retract by killing $W$. Its homology in positive auxiliary degrees is therefore zero. Write $z=t^N$. Its quotient algebra has Hilbert series $(1-az+rz^2)^{-1}$ by Lemma~\ref{inert-hilbert}. This has nonnegative coefficients, so $r\leq a^2/4$: otherwise its radius would be finite but the denominator would have no positive real root, contrary to Pringsheim's theorem. For each $0\leq r\leq\lfloor a^2/4\rfloor$, take $U=E\oplus G$ with $\dim E=\lfloor a/2\rfloor$ and $\dim G=\lceil a/2\rceil$, and choose $r$ distinct mixed brackets. They are inert by Lemma~\ref{inert-hilbert}. The orbit description and \eqref{counts} give \eqref{quadorbits}.
\end{proof}

The proof shows, in particular, that the orbit descriptions refer to all rational types represented by dimension-minimal spaces, not only those obtained initially as products of wedges. The space $\I_{a,r}^{(N)}$ is defined by a homological condition; the theorem does not assert that its individual orbits have been enumerated.

\begin{proof}[Proof of Theorem~\ref{main-betti}]
For $b<0$, the wedge in the theorem realizes $F^{-1}$ in dimension $2N+1$ by the tensor algebra formula. Corollary~\ref{dimension} makes this dimension minimal. In a model in that dimension only $U,W$ occur, the differential is zero, and \eqref{counts} gives $w=-b$. Thus the rational type is unique.

For $b>0$, the mixed-bracket construction in the proof of Theorem~\ref{orbits} gives a realization for each integer $r$ in the asserted interval, with $w=r-b$. The degree bound gives optimality. Conversely all optimal realizations have these dimensions by Proposition~\ref{structure} and Theorem~\ref{orbits}. This gives \eqref{bettiquad}. Their differential is purely quadratic; hence all are formal by the classical quadratic minimal Lie model characterization of formality \cite{NM}. Coformality was proved in Proposition~\ref{structure}. Finally, if $a_N=\alpha^N+\alpha_2^N$ and $b_N=(\alpha\alpha_2)^N$, the strict Perron inequality yields $a_N\sim\alpha^N$ and $|b_N|/a_N^2\to0$. The asymptotic number follows by counting the integers in \eqref{bettiquad}.
\end{proof}

\begin{corollary}\label{negativecubic}
Suppose $c<0$, $a\geq1$, and $b\leq\lfloor a^2/4\rfloor$. Then $\delta(F)=3N+1$. Every optimal realization is formal and coformal, and its ordinary Poincar\'e polynomial has the form
\[
 1+at^{N+1}+(r-b)t^{2N+1}+rt^{2N+2}-ct^{3N+1},
\]
where $\max(0,b)\leq r\leq\lfloor a^2/4\rfloor$. Each such polynomial occurs. The rational types for fixed $r$ are the orbits $\I_{a,r}^{(N)}/\GL(U)$.
\end{corollary}
\begin{proof}
There is no generator space $Z_3$, and $v=-c$ by \eqref{counts}. The space is rationally the wedge of the complex for $S$ with $w$ spheres of degree $2N+1$ and $-c$ spheres of degree $3N+1$. The relation bound, realization and formality follow as in the quadratic case. The same degree bound proves optimality.
\end{proof}

\begin{corollary}
For a cubic Perron number $\alpha$, write $Q_N(u)=1-a_Nu+b_Nu^2+c_Nu^3$. Along the powers with $c_N<0$, for all sufficiently large $N$ the number of distinct ordinary Poincar\'e polynomials of optimal realizations is
\[
 \left\lfloor a_N^2/4\right\rfloor-\max(0,b_N)+1
 \sim \alpha^{2N}/4.
\]
\end{corollary}
\begin{proof}
Count the admissible integers $r$ in Corollary~\ref{negativecubic}. The strict Perron inequality gives $a_N\sim\alpha^N$ and $b_N=o(a_N^2)$, so the interval is nonempty for sufficiently large $N$ and the claimed asymptotic follows.
\end{proof}

\begin{proposition}\label{positive-count}
Suppose $c>0$, and consider a sequence of integral triples $(a,b,c)$ with $a\to\infty$, $b=o(a^2)$ and $c=o(a^3)$. For $N\geq2$, the reciprocal series $F^{-1}$ has minimum realization dimension $3N+2$ for all sufficiently large $a$. The number $\mathcal B(F)$ of distinct ordinary Poincar\'e polynomials at this dimension satisfies
\[
 \left(\frac1{64}+o(1)\right)a^5\leq\mathcal B(F)=O(a^5).
\]
The bounds are independent of the parity of $N$.
\end{proposition}
\begin{proof}
By Proposition~\ref{structure}, each realization at the dimension bound has ordinary Poincar\'e polynomial
\begin{equation}\label{positive-betti}
 1+at^{N+1}+(r-b)t^{2N+1}+rt^{2N+2}
 +(s-c)t^{3N+1}+st^{3N+2}.
\end{equation}
The exponents displayed here are distinct since $N\geq2$. Thus distinct pairs $(r,s)$ give distinct polynomials.

Put $p=\lfloor a/2\rfloor$, $q=a-p$, and split $U=E\oplus G$ with dimensions $p,q$. For each integer $r$ with $\max(0,b)\leq r\leq pq$, choose $r$ distinct basis brackets in $[E,G]$ as the images of $Z_2$. Put $w=r-b$. Whenever $c\leq s\leq pw$, choose $s$ distinct basis brackets in $[E,W]$ as the images of $Z_3$ and put $v=s-c$. The leading words of the entire family run from the $E$-letters to the disjoint set of $G$- and $W$-letters. Lemma~\ref{inert-hilbert} gives inertia. The cellular realization in Theorem~\ref{orbits} has the prescribed series by \eqref{counts}, and has dimension $3N+2$ since $s\geq c>0$. Corollary~\ref{dimension} makes this dimension minimal. For large $a$ the interval for $s$ is nonempty at $r=pq$, since $p(pq-b)\sim a^3/8$.

The construction therefore gives at least
\[
 \sum_{r=\max(0,b)}^{pq}\max\{0,p(r-b)-c+1\}
\]
different polynomials. To evaluate this sum, put $R=pq$ and $L=\max(0,b)$. Uniformly for $0\leq r\leq R$, the difference between $\max\{0,p(r-b)-c+1\}$ and $pr$ has absolute value at most $p|b|+c+1=o(a^3)$, by the Lipschitz property of the positive-part function. Omitting the $L=o(a^2)$ initial terms changes $\sum_{r=0}^R pr$ by $o(a^5)$. Since $p\sim a/2$ and $R\sim a^2/4$, the lower bound is $(1/64+o(1))a^5$.

For the upper bound, injectivity of the relation maps established after \eqref{R} gives $r\leq\dim\Lie^2(U)\leq a(a+1)/2$ and $s\leq\dim K_S+aw$. In particular $r=O(a^2)$ and $w=r-b=O(a^2)$. The embedding of the free Lie algebra into the tensor algebra gives $\dim K_S\leq a^3$. Hence $s=O(a^3)$ and there are at most $O(a^5)$ possible integer pairs. This proves the assertion.
\end{proof}

\section{A formality obstruction for cubic models}\label{sec:formality}
We now compute the obstruction to removing the cubic part of the differential. This section applies to every model of the form \eqref{model}--\eqref{dmodel} with $N\geq2$, even without assuming inertia. In the notation of \eqref{K}, decompose the differential on $Z_3$ as
\begin{equation}\label{split}
 \partial z=m(z)+\tau(z),\qquad m:Z_3\to M,
 \quad\tau:Z_3\to\Lie^3(U).
\end{equation}
Write $\overline\tau$ for its composite with the quotient onto $K_S$. Define a linear map
\begin{equation}\label{Phi}
 \begin{split}
 \Phi:\Hom(W,\Lie^2(U)/S)&\longrightarrow\Hom(Z_3,K_S),\\
 \Phi(f)(z)&=\sum_i[u_i,f(w_i)]\pmod{[U,S]},
 \end{split}
\end{equation}
where $m(z)=\sum_i[u_i,w_i]$. This is independent of the expression of $m(z)$, by the tensor product description of $M$, and of the representatives of $f(w_i)$, since $[U,S]$ is zero in $K_S$. Let
\begin{equation}\label{obst}
 \Ocal(S,m)=\operatorname{coker}\Phi.
\end{equation}
It is a finite-dimensional rational vector space. For a chosen identification of the quadratic model, define the obstruction class $\mathfrak{o}(X)=[\overline\tau]\in\Ocal(S,m)$. Its vanishing is independent of the choice of identification; the class itself is transported by the induced isomorphism of cokernels. Formality concerns the vanishing of this particular class, not the vanishing of the entire vector space. Notice that its numerator is $\Hom(Z_3,K_S)$, not $\Hom(\im m,K_S)$ in general.

For clarity, formality means that the commutative model $A_{PL}(X)$ is connected to $(H^*(X;\Q),0)$ by quasi-isomorphisms; coformality means that a differential Lie model is connected to its homology Lie algebra with zero differential by quasi-isomorphisms. We recall the particular classical Lie model fact that will be used. If $(\Lie(V),\partial)$ is minimal and $H=H^*(X;\Q)$, the quadratic component $\partial_2$ is the desuspension, with the usual suspension signs, of the reduced homology coproduct dual to multiplication in $H$. Consequently $(\Lie(V),\partial_2)$ is a minimal Lie model of the formal rational type with cohomology algebra $H$. In particular,
\begin{equation}\label{formchar}
 X\text{ is formal}\quad\Longleftrightarrow\quad
 (\Lie(V),\partial)\cong(\Lie(V),\partial_2).
\end{equation}
This is precisely the equivalence in Neisendorfer--Miller \cite[Proposition 3.2(c)--(d), pp.~570--571]{NM}; their Proposition 2.4 supplies the identification of the generators with desuspended reduced homology. One way to see the identification of the quadratic component is to apply the Chevalley--Eilenberg chain construction to the free Lie model. The projection of its length-one chains to $sV$ gives the homology identification; a length-two correction to a representative of $sv$ cancels $s\partial_2 v$ by the bracket differential. The reduced diagonal on that correction recovers exactly the dual cup product. The Lie cobar construction of the homology coalgebra with zero differential is therefore $(\Lie(V),\partial_2)$, and minimal model uniqueness gives \eqref{formchar}. We use Lie-model formality of the space in the sense of \eqref{formchar}, not formality of the differential Lie algebra itself (the latter is coformality of the space).

\begin{theorem}\label{formcriterion}
For a space with minimal Lie model \eqref{model}--\eqref{dmodel}, one has
\begin{equation}\label{iff}
 X\text{ is formal}\quad\Longleftrightarrow\quad
 [\overline\tau]=0\quad\text{in }\Ocal(S,m).
\end{equation}
In particular, if the relations are inert and $\ker m\ne0$, then $X$ is nonformal. If $m$ is injective and $B=\im m$, then the obstruction space is equivalently
\begin{equation}\label{graphobst}
 \frac{\Hom(B,K_S)}{\{\Phi_f|_B:f\in\Hom(W,\Lie^2(U)/S)\}},\qquad
 \Phi_f\left(\sum_i[u_i,w_i]\right)=\sum_i[u_i,f(w_i)].
\end{equation}
\end{theorem}
\begin{proof}
Write $\partial_2$ for the quadratic part. Its restriction to $Z_2$ is unchanged, and $\partial_2 z=m(z)$ for $z\in Z_3$. Suppose first that $\overline\tau=\Phi(f)$. Choose a lift $\widetilde f:W\to\Lie^2(U)$. Define a map from the model with differential $\partial$ to the model with differential $\partial_2$ by fixing $U,T,Z_2$ and sending $w$ to $w-\widetilde f(w)$. The image of $\partial z$ is
\[
 m(z)+\tau(z)-\sum_i[u_i,\widetilde f(w_i)].
\]
The last two terms together lie in $[U,S]$, and every element of $[U,S]$ is in $\partial_2[U,Z_2]$. Choose a linear correction $q(z)\in[U,Z_2]$ whose $\partial_2$ equals that difference, and send $z$ to $z+q(z)$. The resulting map commutes with the differential. It has identity linear part and is triangular by degree, and is therefore an isomorphism. Equation \eqref{formchar} proves formality.

Conversely, if $X$ is formal, choose an isomorphism from $(\Lie(V),\partial)$ to $(\Lie(V),\partial_2)$ as in \eqref{formchar}. Its linear part on indecomposables induces an invertible linear map on each generating space. Comparing terms of bracket length two in the chain map identity shows that its linear part, extended to the free Lie algebra, is a differential automorphism of $(\Lie(V),\partial_2)$. Postcomposing by its inverse, we may therefore assume identity linear part. The possible decomposable corrections have already been enumerated in the proof of Theorem~\ref{orbits}: only a map $W\to\Lie^2(U)$ and a map $Z_3\to[U,Z_2]$ can affect the differential on $Z_3$. Thus the chain map identity on $Z_3$, reduced modulo $[U,S]$, gives $\overline\tau=\Phi(f)$ for a suitable $f$, up to replacing $f$ by its negative. This proves necessity.

If the relations are inert, the map $z\mapsto(\overline\tau(z),m(z))$ is injective by the argument after \eqref{R}. For a nonzero $z\in\ker m$, its $\overline\tau(z)$ is nonzero, whereas every element in the image of $\Phi$ vanishes at $z$. The obstruction cannot vanish. Finally if $m$ is injective, identification of $Z_3$ with $B$ gives \eqref{graphobst}.
\end{proof}

\begin{corollary}\label{rankcriterion}
Choose rational bases in the source and target of \eqref{Phi}. Let $A_\Phi$ denote the matrix of $\Phi$ and $b_\tau$ the column of coordinates of $\overline\tau$. Then
\[
 X\text{ is formal}\quad\Longleftrightarrow\quad
 \operatorname{rank}A_\Phi=\operatorname{rank}(A_\Phi\mid b_\tau).
\]
Moreover, $\dim\Ocal(S,m)=(\dim Z_3)(\dim K_S)-\operatorname{rank}A_\Phi$.
\end{corollary}
\begin{proof}
By Theorem~\ref{formcriterion}, formality is equivalent to solvability of the rational linear system $A_\Phi x=b_\tau$. The dimension formula follows from rank--nullity.
\end{proof}

There is also a fixed-cohomology version of the criterion. Fix a cohomology algebra $H$ supported in the degrees of \eqref{homdeg}, with the quadratic Lie differential specified by maps $\partial_2:Z_2\to\Lie^2(U)$ and $m:Z_3\to M$. All the positive cup products are represented by these two maps: the degree sums in \eqref{homdeg} leave only products of degrees $(N+1,N+1)$ and $(N+1,2N+1)$. The space $T$ is dual to the degree $3N+1$ cohomology. Thus, keeping $H$ fixed, the only possible change to the differential in a minimal Lie model is the map $\tau$ of \eqref{split}.

\begin{corollary}\label{fixedH}
With the preceding fixed cohomology data and $N\geq2$, the rational types equipped with an identification of their cohomology algebra with $H$ are parametrized by $\Ocal(S,m)$. Forgetting the identification amounts to taking the orbit set
\begin{equation}\label{fixed-orbits}
 \Ocal(S,m)/\operatorname{Aut}_{\mathrm{gr\,alg}}(H).
\end{equation}
If one prescribes in addition a reciprocal loop space series as in Proposition~\ref{structure}, and the dimensions satisfy \eqref{counts}, the desired subset is exactly the subset of these orbits represented by inert differentials, with the stated dimension restrictions.
\end{corollary}
\begin{proof}
Each map $\tau$ defines a differential squaring to zero, since every term of its image and of the quadratic differential on $Z_3$ is a word in closed generators. It has the same cohomology algebra, as follows from the identification of the quadratic component with the dual cup product. Every such model is realizable by the finite cell attachment construction in the proof of Theorem~\ref{orbits}, which does not require inertia for its cellular realization.

An isomorphism preserving the chosen cohomology identification has identity linear part. Comparing two differentials, the calculation in the proof of Theorem~\ref{formcriterion} says precisely that their cubic components differ, modulo $[U,S]$, by an element of $\im\Phi$. Thus the marked types are parametrized by \eqref{obst}. An automorphism of $H$ corresponds, after duality and desuspension, to an invertible graded linear map of the generating spaces preserving $\partial_2$. In particular it preserves the quadratic relation data. Such maps act on the cokernel: on the cubic component they act through the induced map on $K_S$ and the inverse map on $Z_3$. The relation $\Phi(f)$ is carried to a relation of the same form. Conversely, every isomorphism of the unmarked models has such a linear part; after removing it, the remaining map is of identity linear part. This gives \eqref{fixed-orbits}. The final assertion follows from Lemma~\ref{inert-sparse} and the series formula \eqref{inert-series}.
\end{proof}

\begin{remark}
Corollary~\ref{fixedH} is an explicit small-degree calculation of the model orbit set, in the spirit of the deformation theory in \cite{HS,SS}. It does not require an identification of the cokernel in \eqref{obst} with an entire derivation cohomology group for a different choice of resolution. For the formality criterion the zero class is invariant under all automorphisms, so that no additional quotient is needed to decide formality. For the classification of rational types, however, the full action in \eqref{fixed-orbits} is essential. In particular, on the inert locus, $R\cap K_S$ gives an obstruction when it is nonzero, but its vanishing alone is insufficient, as the example in Section~\ref{sec:perron} will show.
\end{remark}

\section{Quadratic relation orbits}\label{sec:quadratic}
We record some explicit information about the orbit set in \eqref{quadorbits}. For a vector space $U$ concentrated in degree $N$ one has
\begin{equation}\label{parity}
 \Lie^2(U)\cong
 \begin{cases}\Lambda^2 U,&N\text{ even},\\ \operatorname{Sym}^2 U,&N\text{ odd}.\end{cases}
\end{equation}
Via a basis these tensors can be viewed as alternating or symmetric matrices, respectively; equivalently they are alternating or symmetric bilinear forms on $U^*$. Tensor rank and the simultaneous isotropic subspaces of a family are invariant under $\GL(U)$.

\begin{proposition}\label{onerelement}
Let $a\geq2$ and $S$ be a one-dimensional subspace of $\Lie^2(U)$, with $\dim U=a$.
If $N$ is even, every $S$ is inert, and its orbit is determined by the even rank of a nonzero element of $S$. There are $\lfloor a/2\rfloor$ orbits. If $N$ is odd, $S$ is inert if and only if its nonzero elements have rank at least two. The orbit set is the set of rational symmetric forms of rank at least two up to congruence and nonzero scalar multiplication. In particular it is infinite.
\end{proposition}
\begin{proof}
For even $N$ a nonzero alternating form has rank at least two, and can be put in its usual block form. Its leading word for a suitable degree-lexicographic order is $x_1x_2$ with distinct letters, so inertia follows from Lemma~\ref{inert-hilbert}. Alternating forms over $\Q$ are classified by their rank, which proves the first assertion.

For odd $N$ we view a nonzero relation as a symmetric tensor. If it has rank at least two, extend scalars to an algebraic closure of $\Q$ and choose an isotropic covector outside its radical. Choose a second covector pairing nontrivially with the first and extend to a basis. With the dual basis of $U$, and the first letter largest, the coefficient of $x_1^2$ is zero and that of $x_1x_2$ is nonzero. The leading word has no self-overlap, hence the family is inert over the extension field. Homology commutes with extension of scalars and this implies inertia over $\Q$.

If the rank is one, a nonzero scalar multiple of the relation is $x^2$ in the enveloping algebra, with $|x|=N$ odd. Choose a generator $z$ of degree $2N+1$ with $\partial z=x^2$. The element $xz+zx$ is a nonzero cycle of auxiliary degree one and internal degree $3N$. There is no element of auxiliary degree two in this internal degree, so the cycle is not a boundary. The relation is not inert. Finally the action on lines is precisely projective congruence. Rank-two forms $\langle 1,p\rangle$, extended by a radical of dimension $a-2$, for distinct positive primes $p$, have different determinant square classes on their nondegenerate quotients. These square classes are unchanged by congruence and by multiplication by a scalar in rank two. This proves infinitude.
\end{proof}

The largest possible number of quadratic inert relations need not imply uniqueness either.
\begin{proposition}\label{extreme}
Let $p=\lfloor a/2\rfloor$, $q=\lceil a/2\rceil$ and $r=pq$. If $N$ is odd and $a\geq4$, or if $N$ is even and $a\geq5$, there exist two inequivalent inert $r$-dimensional relation subspaces of $\Lie^2(U)$.
\end{proposition}
\begin{proof}
Split $U=E\oplus G$, with bases $x_i$ of $E$ and $y_j$ of $G$, of dimensions $p$ and $q$. Take $S_0=[E,G]$. Let $S_1$ be spanned by the same mixed brackets except that $[x_1,y_1]$ is replaced by
\[
 [x_1,y_1]+\begin{cases}[y_2,y_2],&N\text{ odd},\\ [y_2,y_3],&N\text{ even}.\end{cases}
\]
The hypotheses ensure the indicated letters exist. With all $x$-letters ordered above all $y$-letters, both sets have the same leading words $x_i y_j$. They are inert and have dimension $pq$.

We distinguish the subspaces by viewing them as families of bilinear forms on $U^*=E^*\oplus G^*$. The family $S_0$ vanishes on both $E^*\times E^*$ and $G^*\times G^*$. If a common totally isotropic subspace $L$ for $S_1$ contains a nonzero vector in $E^*$ and a vector whose $G^*$-component is nonzero, one of the mixed forms pairs these vectors nontrivially. The added term, involving only the $y$-coordinates, does not affect this pairing. Thus every common totally isotropic subspace not contained in $E^*$ has trivial intersection with $E^*$. Such a subspace of dimension $q$ must be the graph of a map $G^*\to E^*$.

On this graph, the restriction of the modified form is, up to nonzero constants, the symmetrization or alternation of a form $\ell\otimes y_1$ plus $y_2^2$ in the symmetric case or $y_2\wedge y_3$ in the alternating case. Here $y_1,y_2,y_3$ are coordinate functions on $G^*$. It cannot vanish, as is seen by restricting to $\ker y_1$. Therefore $S_1$ has no common totally isotropic $q$-space except possibly $E^*$ itself when $p=q$. If $q>p$, it has none, while $S_0$ has one. If $p=q$, it has exactly one, while $S_0$ has at least two. These are congruence invariants, so $S_0$ and $S_1$ are inequivalent.
\end{proof}

We now give a family with infinitely many inequivalent subspaces and fixed dimensions. Its construction will also be used for cubics.
\begin{proposition}\label{pencil}
Let $a\geq8$ and $2\leq r\leq2+\lfloor(a-8)^2/4\rfloor$. Then $\I_{a,r}^{(N)}/\GL(U)$ is infinite, for either parity of $N$.
\end{proposition}
\begin{proof}
Take an eight-dimensional subspace $U_0$ with basis $x_1,\ldots,x_4,y_1,\ldots,y_4$ and write $U=U_0\oplus U_1$. For $\lambda\in\Q$, $\lambda>2$, put
\[
 \rho_1=\sum_{i=1}^4[x_i,y_i],\qquad
 \rho_{2,\lambda}=[x_2,y_2]+2[x_3,y_3]+\lambda[x_4,y_4],
\]
and $S^0_\lambda=\langle\rho_1,\rho_{2,\lambda}\rangle$. Decompose $U_1=E\oplus G$ into two subspaces whose dimensions differ by at most one. Choose $r-2$ distinct mixed brackets from $[E,G]$, and let $D$ be their span. Set $S_\lambda=S^0_\lambda\oplus D$. All these relations lie in a mixed-bracket space on two disjoint sets of letters, so they are inert.

In either parity the matrix of $u\rho_1+v\rho_{2,\lambda}$ is a direct sum of four two-by-two blocks with coefficients $u,u+v,u+2v,u+\lambda v$. A nonzero tensor in the pencil has rank eight except at the four points
\[
 [0:1],\quad[-1:1],\quad[-2:1],\quad[-\lambda:1]
\]
of the parameter projective line, where it has rank six. The subspace $D$ can be recovered intrinsically as the span of all elements of $S_\lambda$ of rank at most two: it has a basis of rank-two tensors, and a tensor with nonzero pencil component has rank at least six. This uses the direct-sum support of the two tensor blocks. For a class in $S_\lambda/D$, the minimum rank of a representative equals the rank of its pencil component, because adding an element of $D$ adds a matrix block of nonnegative rank. Thus the four-point rank-drop set is an invariant of $S_\lambda$ up to projective equivalence. The cross-ratio, up to the six values obtained by permutations of four points, is an invariant of this set. One choice of ordering gives $2(\lambda-1)/\lambda$, a nonconstant rational function of $\lambda$. Hence infinitely many rational values of $\lambda$ give inequivalent subspaces.
\end{proof}

Theorems~\ref{orbits} and \ref{main-betti} now yield an infinite family of optimal quadratic realizations with the same Betti numbers whenever $b>0$ and the interval in Proposition~\ref{pencil} contains an $r\geq b$. In particular, for $b=1$ and odd $N$, Proposition~\ref{onerelement} already proves infinitude at the minimum possible Betti numbers. Proposition~\ref{extreme} rules out general uniqueness at the maximum relation count in its stated range; it is not an enumeration of all orbits at this endpoint.

\section{Applications to Perron numbers}\label{sec:perron}
For $d=2$ or $3$, write
\[
 Q_N(u)=1-a_Nu+b_Nu^2+c_Nu^3,
\]
where $c_N=0$ in degree two. Put $\rho=\max_{i\geq2}|\alpha_i|<\alpha$. Since the coefficients of $Q_N$ are elementary symmetric functions of the conjugate powers, they are integers, and
\begin{equation}\label{asymp}
 a_N\sim\alpha^N,\qquad b_N=o(a_N^2),\qquad c_N=o(a_N^3).
\end{equation}
For instance, the terms in $b_N$ have modulus bounded by a fixed multiple of $(\alpha\rho)^N$, and in degree three $|c_N|\leq(\alpha\rho^2)^N$. The leading coefficient is nonzero because the norm is nonzero. From now on suppress the subscript $N$ on $a,b,c$.

\begin{proof}[Proof of Theorem~\ref{main-card}]
For degree two, the asserted dimension and unique type when $b<0$ are given in Theorem~\ref{main-betti}. When $b>0$, \eqref{asymp} ensures $b\leq\lfloor a^2/4\rfloor$ for large $N$. In fact $a\geq8$ and
\[
 \max(2,b)\leq 2+\lfloor(a-8)^2/4\rfloor.
\]
Take $r=\max(2,b)$ in Proposition~\ref{pencil}. This gives infinitely many distinct types with fixed Betti numbers at dimension $2N+2$. Since $b=\Norm(\alpha)^N$, this proves the quadratic part, except for countability which we establish below.

In degree three, use the pencil in Proposition~\ref{pencil} on $U_0$, and split the remaining $a-8$ generators into spaces $E,G$ of dimensions $p=\lfloor(a-8)/2\rfloor$ and $q=a-8-p$. Take all mixed brackets $[E,G]$ in addition to the pencil. Thus the quadratic relation count is $r=2+pq$. Set $w=r-b$, which is nonnegative for large $N$ by \eqref{asymp}; indeed $w\sim a^2/4$. The relation subspaces $S_\lambda=S^0_\lambda\oplus[E,G]$ retain their cross-ratio invariants.

If $c<0$, take $v=-c$ and $s=0$. These are admissible data by the mixed-bracket criterion, and the resulting spaces have dimension $3N+1$. If $c>0$, take $v=0$ and $s=c$. In the space of mixed brackets $[E,W]$ there are $pw$ independent basis brackets, with $pw\sim a^3/8$. Hence $s\leq pw$ by \eqref{asymp}. Choose $s$ of these brackets for the differential of $Z_3$. The whole family has leading words from one set of letters to a disjoint second set, both for the quadratic and mixed-degree relations. It is therefore inert. This gives spaces of dimension $3N+2$. In either case the coefficient relations \eqref{counts} and the dimension bound prove exact realization and optimality.

By the orbit classification in Theorem~\ref{orbits}, any isomorphism must carry the quadratic relation space $S_\lambda$ to the other such space via a linear isomorphism on the lowest-degree generating space $U$. Proposition~\ref{pencil} then distinguishes infinitely many rational types. The dimensions of every generating space, hence all Betti numbers, are independent of $\lambda$. Coformality of all optimal realizations follows from Proposition~\ref{structure}. Finally all of the orbit data are finite-dimensional rational data, with integer dimension parameters. There are only countably many such data, so that the infinite cases are countably infinite. Since $c=-\Norm(\alpha)^N$ in degree three, the claimed dimension formula and cardinalities follow.
\end{proof}

All the spaces realizing a fixed series also have the same dimensions of their rational homotopy groups, not merely the same loop space Betti numbers. Indeed, Milnor--Moore and graded PBW give, for $L=\pi_*(\Omega X)\otimes\Q$,
\[
 P_{\Omega X}(t)=
 \prod_{j\text{ even},\,j>0}(1-t^j)^{-\dim L_j}
 \prod_{j\text{ odd}}(1+t^j)^{\dim L_j}.
\]
The dimensions $\dim L_j$ are recovered recursively by comparing coefficients in increasing degree. The Lie bracket itself, which is used in the orbit classification, is not determined by those dimensions.

\begin{proof}[Proof of Theorem~\ref{main-growth}]
The two quadratic branches follow from Theorem~\ref{main-betti}; the negative cubic branch follows from Corollary~\ref{negativecubic} by counting $r$. In the positive cubic branch, \eqref{asymp} and Proposition~\ref{positive-count} give $\mathcal B_N=\Theta(a_N^5)=\Theta(\alpha^{5N})$. Taking logarithms and dividing by $N$ proves the last assertion.
\end{proof}

\begin{proof}[Proof of Theorem~\ref{main-density}]
In both branches the ordinary Poincar\'e polynomials are indexed by $L\leq r\leq R$, where $R=\lfloor a^2/4\rfloor$ and $L=b$ in the positive quadratic branch, or $L=\max(0,b)$ in the negative cubic branch. Proposition~\ref{pencil}, together with the orbit descriptions, gives infinite fibers for every integer in the subinterval
\[
 \max(2,L)\leq r\leq 2+\lfloor(a-8)^2/4\rfloor.
\]
For sufficiently large $N$ this subinterval is nonempty by \eqref{asymp}. At most two integers are lost at the lower end, and the difference between the upper endpoints is $4a-18$, since subtracting eight from $a$ changes $a^2/4$ by the integer $4a-16$. Hence at most $O(a)$ polynomials are not covered by the infinite-fiber construction. The total number is $R-L+1\sim a^2/4$. Dividing gives the claimed estimate by \eqref{asymp}; countability follows from Theorem~\ref{main-card}.
\end{proof}

The following observation permits us to vary the cubic differential while keeping the entire cohomology algebra and the loop space series fixed.
\begin{lemma}\label{perturb-inert}
Suppose that a quadratic model of the form \eqref{model}--\eqref{dmodel}, with $\partial_2Z_3\subseteq[U,W]$, is inert. Then for every linear map $\tau:Z_3\to\Lie^3(U)$ the model obtained by replacing $\partial_2 z$ with $\partial_2 z+\tau(z)$ on $Z_3$ is inert.
\end{lemma}
\begin{proof}
In the enveloping complex assign filtration weight one to the generators in $W$ and $Z_3$, and zero to the generators in $U,T,Z_2$. Extend additively to tensor words. The quadratic differential preserves this weight, whereas the cubic perturbation lowers it by one. Hence the increasing filtration by weight is a filtration by subcomplexes, and the associated graded differential is precisely $\partial_2$. The internal degree and the auxiliary degree are as in Lemma~\ref{inert-sparse}; the perturbed differential still preserves internal degree and lowers auxiliary degree by one. In every fixed internal degree the filtration is finite because every generator has positive internal degree. The associated graded homology is concentrated in auxiliary degree zero by the inertia assumption. The filtered spectral sequence, or induction on filtration weight using the long exact sequences, implies that the perturbed homology vanishes in every positive auxiliary degree. Its auxiliary-degree-zero homology is the quotient by the perturbed relations. This proves inertia as defined in \eqref{projection}.
\end{proof}

\begin{proof}[Proof of Theorem~\ref{main-formal}]
If $c<0$, there are no degree $3N+1$ relation generators. The differential is purely quadratic, so all optimal spaces are formal and coformal by Corollary~\ref{negativecubic}.

Suppose $c>0$. Reserve a four-dimensional subspace $A$ of $U$ and split the remaining generators into $E,G$ of dimensions $p=\lfloor(a-4)/2\rfloor$ and $q=a-4-p$. Take $S=[E,G]$, $r=pq$, $w=r-b$, $v=0$ and $s=c$. By \eqref{asymp}, $w\sim a^2/4$ and $pw\sim a^3/8$, so for sufficiently large $N$ one can choose $s$ distinct basis brackets in $[E,W]$ as the images under $m$ of a basis $z_1,\ldots,z_s$ of $Z_3$, including $m(z_1)=[e_1,w_1]$. The quadratic model is inert by Lemma~\ref{inert-hilbert}. For every $\rho\in\Lie^3(A)$ replace its differential by
\begin{equation}\label{twist}
 \partial_\rho z_1=[e_1,w_1]+\rho,
 \qquad \partial_\rho z_j=m(z_j)\quad(j>1),
\end{equation}
leaving the other generators unchanged. Lemma~\ref{perturb-inert} gives inertia for all $\rho$, without any restriction on their leading words. By Theorem~\ref{orbits} these models have finite CW realizations $X_\rho$ in dimension $3N+2$, with the required reciprocal series. Their common quadratic differential gives a common cohomology algebra $H_N$ by \eqref{formchar} and its preceding discussion.

We now distinguish the rational types under the full group of allowed changes of generators. For a subspace of $\Lie^2(U)\subseteq U\otimes U$, define its support to be the span of all contractions of its tensors against linear functionals in either tensor factor. This is the smallest subspace $J\subseteq U$ for which the subspace of relations lies in $J\otimes J$. It is functorial under linear isomorphisms. In our case the support of $S$ is exactly $J=E\oplus G$, since both factors are nonzero and all mixed brackets occur. Put $\overline U=U/J$. The Lie projection onto $\Lie(\overline U)$ induces a surjection $K_S\to\Lie^3(\overline U)$ since it kills $[U,S]$. Under this projection all elements of $\im\Phi$ vanish, because every $m(z)$ belongs to $[E,W]$. Thus the projected cubic map is unchanged by identity-linear-part changes of generators. Under arbitrary model isomorphisms its image transforms by the induced linear isomorphism of $\overline U$, since the linear parts preserve the quadratic data, and precomposition by an invertible map on $Z_3$ does not change its image. This is also a direct consequence of the action in Corollary~\ref{fixedH}.

For $\rho\ne0$, the image of the projected cubic map is the line $\Q\rho$ in $\Lie^3(\overline U)\cong\Lie^3(A)$. It follows that rational equivalence of $X_\rho$ and $X_{\rho'}$ implies that these lines lie in the same $\GL(A)$-orbit. Moreover the projected cubic map is nonzero, so Theorem~\ref{formcriterion} shows that $X_\rho$ is not formal.

For completeness, the dimension of $\Lie^3(A)$ for $h=\dim A$ generators of common parity is $(h^3-h)/3$. This follows by comparing the coefficient of degree three (in bracket length) in the graded PBW identity for $T(A)$. In even parity the contributions other than the length-three Lie component are $\binom{h+2}{3}+h\binom h2$; in odd parity they are $\binom h3+h\binom{h+1}{2}$. Subtracting either expression from $h^3$ gives the stated dimension. For $h=4$ the projective space of lines has dimension $19$. Over an algebraic closure every $\GL(A)$-orbit has closure of dimension at most $16$, the dimension of the group (indeed at most $15$, since scalars act trivially on lines). A finite union of such closures cannot contain all rational points of this projective space: rational points are Zariski dense, as follows from the fact that a polynomial over an algebraic closure vanishing on all rational tuples is zero. Consequently there are infinitely many $\GL(A)(\Q)$-orbits of rational lines. Choosing representatives gives infinitely many pairwise inequivalent nonformal optimal types with cohomology algebra $H_N$.

The model with $\rho=0$ is formal. Any formal rational space with this cohomology algebra has the same rational type as $X_0$, by the definition of formality and the equivalence of rational spaces with their commutative models. Thus there is exactly one formal type in the full fiber over $H_N$. All types in this fiber are coformal by Proposition~\ref{structure}; the fiber is countable by Theorem~\ref{main-card}. This proves the assertion.
\end{proof}

\begin{remark}
The construction \eqref{twist} uses an injective mixed quadratic part. Consequently $R\cap K_S=0$ for every member of the family. Nevertheless every member with $\rho\ne0$ is nonformal. Thus the full quotient obstruction in Theorem~\ref{formcriterion}, rather than merely the dimension of this intersection, is necessary even in the inert locus of the optimal realization problem.
\end{remark}

\section{Examples of optimal realizations}
\begin{example}[Quadratic unit]
Let $\alpha=2+\sqrt3$, so its norm is one. Put $a_N=\alpha^N+(2-\sqrt3)^N$. For each $N\geq2$, the number of possible ordinary Poincar\'e polynomials at minimum dimension is exactly $\lfloor a_N^2/4\rfloor$. For $N=2$ this is $49$, since $a_2=14$. In this example one can already apply Proposition~\ref{pencil} with $r=2$: there are infinitely many optimal rational types, all with ordinary Poincar\'e polynomial $1+14t^3+t^5+2t^6$ and loop space Poincar\'e series $(1-14t^2+t^4)^{-1}$.
\end{example}

\begin{example}[A cubic unit of norm one]
Let $\alpha$ be the real root of $x^3-x-1$. The polynomial is irreducible, and its other two roots are complex conjugates of modulus $\alpha^{-1/2}<1$. Thus $\alpha$ is Perron and $\Norm(\alpha)=1$. For $N=5$ the Newton identities give $Q_5(u)=1-5u+4u^2-u^3$. Corollary~\ref{negativecubic} gives the minimum dimension $16$ and all possible ordinary Poincar\'e polynomials
\[
 1+5t^6+(r-4)t^{11}+rt^{12}+t^{16},\qquad 4\leq r\leq6.
\]
The product--wedge space $((S^6\vee S^6)\times(S^6\vee S^6))\vee S^6\vee S^{16}$ realizes the endpoint $r=4$. Its free minimal Lie model has five generators of degree five, four generators of degree eleven whose differentials are the mixed brackets between the two two-dimensional summands, and one closed generator of degree fifteen. All optimal realizations in this example are formal and coformal. In particular the cubic coefficient of the reciprocal polynomial must not be confused with a differential of bracket length three.
\end{example}

\begin{example}[A cubic unit of norm minus one]
Let $\alpha$ be the largest real root of $x^3-2x^2-x+1$. The rational root test proves irreducibility. Its three real roots lie in $(-1,0)$, $(0,1)$ and $(2,3)$, respectively, by the intermediate value theorem; hence it is Perron, with norm $-1$. For sufficiently large odd $N$, the reciprocal polynomial has positive leading coefficient. Theorem~\ref{main-formal} therefore gives both formal and nonformal coformal realizations in the minimum dimension $3N+2$, with identical rational cohomology algebras. For sufficiently large even $N$ the minimum dimension is $3N+1$, and all optimal realizations are formal and coformal.
\end{example}

\section{Further questions}

The classification is formulated in terms of admissible Lie algebras, or equivalently their finite truncations. It does not enumerate the orbits of all finite graded Lie brackets, nor does it give a general effective test of the Tor support condition from an arbitrary finite presentation. A natural problem is to obtain additional hypotheses (for instance suitable quadratic or Koszul presentations) under which admissibility can be checked by finite computations. Another problem is to examine the next dimension above $D$, where new terms in the differential and new interactions among auxiliary-degree homology classes can occur. The present proof relies essentially on the two-column structure of the last-letter spectral sequence and the ability to assign the critical generators a homogeneous auxiliary degree. Neither property should be presumed in a larger dimension range.

We finish by pointing out two restrictions in the present results. First, we assume $N\geq2$ in the general structure and formality theorems. For $N=1$ the degree argument and the sparse inertia lemma do not apply. Second, the orbit descriptions do not give normal forms for arbitrary higher-dimensional subspaces of quadratic and cubic relations, nor do they determine the exact set of Betti numbers in the positive cubic branch, although Theorem~\ref{main-growth} determines its logarithmic growth exponent. Proposition~\ref{extreme} gives nonuniqueness at the largest quadratic relation count for the specified parameters, but the full orbit problem remains open here. The explicit orbit descriptions and counting formulas concern quadratic and cubic Perron numbers. It remains to describe the higher-stage minimal Lie resolutions and their moduli for degrees at least four.

\end{document}